\documentclass[11pt, letterpaper]{article}

\usepackage[margin=1in]{geometry}
\usepackage{amsmath, amsthm, amssymb}
\usepackage{algorithm} 
\usepackage{algpseudocode}
\usepackage{mathrsfs}
\usepackage{hyperref}
\usepackage{setspace}
\usepackage{natbib}
\usepackage{graphicx}
\usepackage{subfigure}

\hypersetup{
    colorlinks=true,
    linkcolor=blue,
    citecolor=blue,
    urlcolor=blue
}
\newtheorem{theorem}{Theorem}[section]
\newtheorem{lemma}[theorem]{Lemma}
\newtheorem{corollary}[theorem]{Corollary}
\newtheorem{proposition}[theorem]{Proposition}

\newtheorem{assumption}[theorem]{Assumption}

\newcommand{\Tr}{\mathrm{Tr}}
\newcommand{\Det}{\mathrm{Det}}

\title{\textbf{Global Complexity of Quasi-Newton Method for Linear Equality Constrained Problem}}

\author{Qiujiang Jin \thanks{These authors contributed equally to this work.}
\thanks{Independent Researcher (\texttt{qiujiangjin0@gmail.com}).}
\and
Hang Yu \footnotemark[1]
\thanks{Independent Researcher (\texttt{hyu4610@gmail.com}).}
}

\date{}

\begin{document}

\maketitle

\begin{abstract}
Recent advances in quasi-Newton methods have established explicit non-asymptotic global convergence rates for unconstrained optimization, while analogous guarantees for constrained optimization remain largely unexplored. In this paper, we propose a BFGS-type quasi-Newton method with an inexact line search for linear equality-constrained optimization (BFGS LECO). The proposed method operates directly on the constrained problem, uses only first-order gradient information, and requires only matrix-vector multiplications at each iteration, avoiding explicit Hessian computations and linear system solves. We establish explicit non-asymptotic global linear and superlinear convergence rates under gradient Lipschitz continuity, strong convexity of the KKT matrix, and Hessian Lipschitz continuity. We further extend our analysis to self-concordant objective functions. To the best of our knowledge, these results provide the first explicit non-asymptotic global superlinear convergence guarantees for a quasi-Newton method in constrained convex optimization. Numerical experiments corroborate our theoretical findings.
\end{abstract}

\section{Introduction}

In this paper, we consider the following convex optimization problem with linear equality constraints:
\begin{equation}\label{eq:problem}
    \begin{split}
        \min_{x \in \mathbb{R}^d} f(x), \\
        \text{s.t.} \quad Ax = b,
    \end{split}
\end{equation}
where the function $f(x)$ is a convex function and $d$ is the dimension. We assume that the matrix $A$ satisfies that $A \in \mathbb{R}^{p \times d}$, with $p \leq d$, and $\text{rank}(A) = p$. Since all the constraints are linear equality constraints, the feasible set is convex. Therefore, the constrained optimization problem \eqref{eq:problem} is a convex optimization problem. We denote $x_*$ as the optimal solution of this problem.

A standard approach to solving the equality-constrained problem \eqref{eq:problem} is to eliminate the equality constraints and apply unconstrained optimization methods. Specifically, the feasible set can be parameterized as
\begin{equation}
    \{x \mid Ax=b\}
    = \{Fz+\tilde{x} \mid z\in\mathbb{R}^{d-p}\},
\end{equation}
where $\tilde{x}$ is any feasible point and $F\in\mathbb{R}^{d\times(d-p)}$ is a null-space basis matrix satisfying $\mathrm{Range}(F)=\mathrm{Null}(A)$ and $\mathrm{Rank}(F)=d-p$. The original problem is thus equivalent to the reduced unconstrained problem
\begin{equation}\label{eq:reduced}
    \min_{z\in\mathbb{R}^{d-p}} 
    \tilde{f}(z):=f(Fz+\tilde{x}),
\end{equation}
whose optimal solution $z_*$ yields $x_*=Fz_*+\tilde{x}$. However, explicitly computing and storing $F$ can be expensive, with a computational cost of up to $\mathcal{O}(d^2p)$ using QR factorization. Moreover, $F$ generally needs to be recomputed whenever $A$ changes, making this approach less attractive for sequential, online, and parametric optimization. Another drawback is that the null-space transformation may destroy sparsity: even when $A$ and $\nabla^2 f(x)$ are sparse, the basis $F$ and the reduced Hessian $\nabla^2\tilde{f}(z)=F^\top\nabla^2 f(Fz+\tilde{x})F$ can be dense, substantially increasing computational and memory costs.

An alternative is the equality-constrained Newton's method. Starting from a feasible point $x_0$, the method computes the Newton direction by minimizing the second-order Taylor approximation of $f$ while preserving feasibility:
\begin{equation}\label{eq:newton-qpp}
\begin{aligned}
    \min_{\Delta x\in\mathbb{R}^d}\quad&
    \nabla f(x_k)^\top\Delta x+
    \frac{1}{2}\Delta x^\top\nabla^2 f(x_k)\Delta x\\
    \text{s.t.}\quad& A\Delta x=0.
\end{aligned}
\end{equation}
The corresponding KKT conditions yield the linear system
\begin{equation}\label{eq:feasible-kkt}
    \begin{bmatrix}
        \nabla^2 f(x_k) & A^\top\\
        A & 0
    \end{bmatrix}
    \begin{bmatrix}
        \Delta x_k\\
        w_k
    \end{bmatrix}
    =-
    \begin{bmatrix}
        \nabla f(x_k)\\
        0
    \end{bmatrix},
\end{equation}
where $w_k\in\mathbb{R}^p$ is the dual variable. When $\nabla^2 f(x_k)$ is positive definite and $A$ has full row rank, this system admits a unique solution. The next iterate is given by $x_{k+1}=x_k+\eta_k\Delta x_k$, where $\eta_k>0$ is an appropriately chosen step size. Under suitable assumptions, such as self-concordance, Newton's method achieves global convergence and local quadratic convergence \citep{boyd04,convexlecture}. However, it requires explicit Hessian computation and the solution of a KKT linear system at each iteration, with a computational cost of up to $\mathcal{O}((d+p)^3)$ using dense direct solvers. These requirements can be prohibitive for large-scale optimization.

Quasi-Newton methods alleviate these computational burdens by approximating the Hessian or its inverse using only first-order gradient information. Classical examples include DFP \citep{davidon1959variable,fletcher1963rapidly}, BFGS \citep{broyden1970convergence,fletcher1970new,goldfarb1970family,shanno1970conditioning}, and Broyden's method \citep{broyden1965class}. Other notable variants include limited-memory BFGS \citep{liu1989limited,nocedal1980updating}, greedy quasi-Newton methods \citep{lin2021greedy,lin2022explicit,rodomanov2020greedy,ji2023greedy}, and online learning-guided methods \citep{jiang2023online,jiang2023accelerated}.

Recent advances in the non-asymptotic analysis of BFGS have established explicit local superlinear convergence rates of $\mathcal{O}((1/\sqrt{t})^t)$ under strong convexity and Lipschitz continuity of the gradient and Hessian \citep{rodomanov2020rates,rodomanov2020ratesnew,ye2023towards,qiujiang2020quasinewton}. These results have subsequently been extended to the global setting \citep{krutikov2023convergence,antonglobal,jin2024non,qiujiang2024quasinewton, Lijun2026BFGS}. In particular, \citep{jin2024non} established explicit global superlinear convergence guarantees for the convex Broyden class under exact line search, while \citep{qiujiang2024quasinewton} extended such guarantees to BFGS with an inexact Armijo--Wolfe line search.

Despite these advances, existing non-asymptotic convergence analyses of quasi-Newton methods have primarily focused on unconstrained optimization, leaving the following question largely unexplored:\textit{Can we develop a quasi-Newton method with explicit global convergence guarantees for constrained convex optimization?}

In this paper, we address this question by proposing a BFGS-type method with an inexact line search for linearly equality-constrained convex optimization. Our method relies exclusively on first-order gradient information and requires only matrix-vector multiplications at each iteration, avoiding both explicit Hessian computation and linear system solves. Under appropriate strong convexity and Lipschitz continuity assumptions, we establish explicit non-asymptotic global linear and superlinear convergence rates. We further extend our analysis to self-concordant objective functions. These results extend the non-asymptotic convergence theory of quasi-Newton methods to equality-constrained convex optimization while overcoming the major computational limitations of classical equality-constrained Newton's methods.

\noindent \textbf{Outline:} The remainder of this paper is organized as follows. In Section~\ref{sec:implementation}, we first briefly review classical BFGS quasi-Newton methods for unconstrained optimization, then we introduce our BFGS-type quasi-Newton method for linearly equality constrained optimization (BFGS LECO) and describe its implementation. In Section~\ref{sec:analysis}, we establish explicit non-asymptotic global linear and superlinear convergence rates for the proposed method under different assumptions. In Section~\ref{sec:experiment}, we present numerical experiments to evaluate the empirical performance of the proposed method and illustrate the theoretical convergence results. Finally, Section~\ref{sec:conclusion} concludes the paper with a discussion of the main findings and directions for future research.

\noindent \textbf{Notations:} $\|\cdot\|$ denotes the $l_2$ norm of matrix or vector. $\sigma_{min}(\cdot)$ denote the smaller singular value of the matrix. $\Tr(\cdot)$ and $\Det(\cdot)$ denote the trace and determinant of the matrix. $A \in \mathbb{S}^d_{++}$ denotes that the matrix $A$ is symmetric positive definite with dimension $d$. Given two symmetric matrix $A$ and $B$, we denote that $A \succeq B$ if and only if $A - B$ is semi-definite positive.

\section{BFGS algorithm for linear equality constrained problem}\label{sec:implementation}

In this section, we first present a brief overview of the quasi-Newton method with special focus on the BFGS method. At each iteration $k$, we denote $x_k$ as the current iterate, $g_k = \nabla f(x_k)$ as the gradient of the objective function, and $B_k$ as the Hessian approximation matrix. The quasi-Newton method update is given by
\begin{equation}\label{QN_update}
    x_{k + 1} = x_k - \eta_k B_k^{-1} g_k,
\end{equation}
where $\eta_k > 0$ is the step size. By defining the variable difference and the gradient difference as
\begin{equation}\label{QN_difference}
    s_k := x_{k + 1} - x_k, \qquad y_t := \nabla f(x_{k + 1}) - \nabla f(x_k),
\end{equation}
the Hessian approximation matrix update for BFGS is defined as follows:
\begin{equation}\label{eq:BFGS_update}
    B_{k + 1} := B_k - \frac{B_k s_k s_k^\top B_k}{s_k^\top B_k s_k} + \frac{y_k y_k^\top}{s_k^\top y_k}.
\end{equation}
Moreover, if we define the inverse of Hessian approximation  as $H_k := B_k^{-1}$, using the Sherman-Morrison-Woodbury formula, we have that
\begin{equation}\label{eq:BFGS_inverse_update}
    H_{k + 1} = (I - \frac{s_k y_k^\top}{y_k^\top s_k}) H_k (I - \frac{ y_k s_k^\top}{s_k^\top y_k}) + \frac{s_k s_k^\top}{y_k^\top s_k}.
\end{equation}
Notice the update of $B_k$ and $H_k$ only requires the matrix vector multiplication. If the function $f$ is convex and the initial Hessian approximation matrix is positive definite, $B_k$ and $H_k$ are positive definite for any iterations $k > 0$ (Chapter 6 \citep{nocedal2006numerical}). In this paper, we only consider the analysis of BFGS when $\eta_k$ is selected based on the inexact liner search scheme with Armijo-Wolfe conditions, defined as
\begin{align}
    f(x_k + \eta_k d_k) & \leq f(x_k) + \alpha \eta_k\nabla{f(x_k)}^\top d_k, \label{sufficient_decrease}\\
    \nabla{f(x_k + \eta_k d_k)}^\top d_k & \geq \beta \nabla{f(x_k)}^\top d_k, \label{curvature_condition}
\end{align}
where $\alpha$ and $\beta$ are the line search parameters, satisfying $0 < \alpha < \beta < 1$ and $0 < \alpha < {1}/{2}$. Notice that there always exists $\eta_k > 0$ satisfying the Armijo-Wolfe conditions as long as $f$ is bounded below; see, e.g.,  Lemma 3.1 in \citep{nocedal2006numerical}.

Now we can proceed to consider the quasi-Newton BFGS method applied to the linear equality constrained problem \eqref{eq:problem}. It is almost the same as the Newton's method and the only difference is that in the linear equation defined in \eqref{eq:feasible-kkt}, the exact Hessian matrix $\nabla^2{f(x_k)}$ is replaced by the Hessian approximation matrix $B_k$:

\begin{equation}\label{eq:bfgs-kkt}
\begin{bmatrix} B_k & A^T\\ A & 0 \end{bmatrix} \begin{bmatrix} d_k\\ w_k \end{bmatrix} = - \begin{bmatrix} \nabla f(x_k)\\ 0 
\end{bmatrix}.
\end{equation}

The following Algorithm~\ref{alg:1} is the complete detailed BFGS quasi-Newton method applied to the linear equality constrained problem. Notice that we have $A d_k = 0$ and hence, $A x_{k + 1} = A x_k + \eta_k A d_k = A x_k.$ Since $A x_0 = b$, using induction, we have that $A x_k = b$ for any $k \geq 0$, i.e., any iteration $x_k$ generated by the Algorithm~\ref{alg:1} satisfied the linear equality condition.

\begin{algorithm}[H]
\caption{BFGS Method for Linear Equality Constrained Optimization (BFGS LECO)}
\label{alg:1}
\begin{algorithmic}[1]
    \State \textbf{Initialization:} Start with any $x_0$ satisfying $Ax_0 = b$ and any $B_0 \in \mathbb{S}^d_{++}$.
    \For{$k = 0, 1, 2, \dots, $}
        \State Solve the linear system \eqref{eq:bfgs-kkt} to get the search direction $d_k$. 
        \State Choose the step size $\eta_k > 0$ satisfying the weak-Wolfe conditions in \eqref{sufficient_decrease} and \eqref{curvature_condition}. 
        \State Update the iterate $x_k$: $x_{k+1} = x_k + \eta_k d_k$. 
        \State Compute $s_k = x_{k + 1} - x_k$, and $y_k = \nabla f(x_{k + 1}) - \nabla f(x_k)$. 
        \State Update the Hessian approximation matrix $B_k$ to $B_{k + 1}$ as defined in \eqref{eq:BFGS_update}. 
    \EndFor
\end{algorithmic}
\end{algorithm}

The major drawback of this Algorithm~\ref{alg:1} is that we need solve the linear equation defined in \eqref{eq:bfgs-kkt}, which can lead to high computational expense as $\mathcal{O}((d + p)^3)$. Notice that $B_k$ is non-singular and $A$ is fully row rank, we have that $A B_k^{-1} A^\top$ is also non-singular. Hence, the matrix defined in the linear system \eqref{eq:bfgs-kkt} is invertible and we can use Schur complement to compute that
\begin{equation}
\begin{bmatrix} B_k & A^\top \\ A & 0 \end{bmatrix}^{-1}
=
\begin{bmatrix}
B_k^{-1} - B_k^{-1} A^\top (A B_k^{-1} A^\top)^{-1} A B_k^{-1} & B_k^{-1} A^\top (A B_k^{-1} A^\top)^{-1} \\
(A B_k^{-1} A^\top)^{-1} A B_k^{-1} & -(A B_k^{-1} A^\top)^{-1}
\end{bmatrix}.
\end{equation}
Hnece, solving the linear system in \eqref{eq:bfgs-kkt} is equivalent to,
\begin{equation}
\begin{bmatrix} d_k \\ w_k \end{bmatrix} = - \begin{bmatrix} B_k & A^\top \\ A & 0 \end{bmatrix}^{-1} \begin{bmatrix} g_k \\ 0 \end{bmatrix}
\end{equation}
which lead to
\begin{equation}
d_k = -B_k^{-1} g_k + B_k^{-1} A^\top (A B_k^{-1} A^\top)^{-1} A B_k^{-1} g_k.
\end{equation}
Notice that we have defined inverse Hessian approximation matrix $H_k$ as $H_k = B_k^{-1}$ and we denote
\begin{equation}
    G_k := (A B_k^{-1} A^\top)^{-1} = (A H_k A^\top)^{-1}.
\end{equation}
We obtain that
\begin{equation}
        d_k = -H_k g_k + H_k A^\top G_k A H_k g_k. 
\end{equation}
Given matrix $H_k$ and $G_k$ at iteration $k$, using some linear algebra techniques, we can update the matrix $G_{k + 1} = (A H_{k + 1} A^\top)^{-1}$ at iteration $k + 1$ as
\begin{equation}\label{eq:G}
    \begin{split}
        & G_{k+1} = G_k - \frac{1}{s_k^\top A^\top u_k \left(v_k^\top G_k v_k - s_k^\top y_k - y_k^\top H_k y_k\right) - \left(u_k^\top v_k - s_k^\top y_k\right)^2 }\\
        & [(v_k^\top G_k v_k - y_k^\top H_k y_k - s_k^\top y_k) u_k u_k^\top + (s_k^\top y_k - u_k^\top v_k)(u_k v_k^\top G_k + G_k v_k u_k^\top) \\
        & + s_k^\top A^\top u_k \, G_k v_k v_k^\top G_k ],
    \end{split}
\end{equation}
where $u_k$ and $v_k$ are defined as
\begin{equation}\label{eq:u}
    u_k := G_k A s_k, \qquad v_k := A H_k y_k.
\end{equation}
Please check proof details in the appendix~\ref{sec:app1}. We call \eqref{eq:G} as the equality reduced form of BFGS update for reduced Hessian approximation matrix $G_k$. 

Notice that we have $A d_k = 0$ and hence, $A x_{k + 1} = A x_k + \eta_k A d_k = A x_k$. We obtain that $As_k = Ax_{k + 1} - Ax_k = 0$ and $u_k = G_k As_k = 0$ for any $k \geq 0$. From \eqref{eq:G}, we get that $G_{k + 1} = G_k$, i.e., matrix $G_k$ is a contant matrix. Therefore, for any $k \geq 0$, we have that $G_k = G_0 = (A H_0 A^\top)^{-1}$. We denote the constant matrix $G$ as
\begin{equation}
    G := (A H_0 A^\top)^{-1}.
\end{equation}
Now, we have the following practical implementation of BFGS Algorithm~\ref{alg:2} applied to the linear equality constrained optimization problem. Notice that the following Algorithm~\ref{alg:2} is equivalent to the Algorithm~\ref{alg:1}. 

\begin{algorithm}[H]
\caption{BFGS Method for Linear Equality Constrained Optimization (BFGS LECO)}
\label{alg:2}
\begin{algorithmic}
    \State \textbf{Initialization:} Start with any $x_0$ where $A x_0 = b$ and any $B_0 \in \mathbb{S}^d_{++}$. Denote that $H_0 = B_0^{-1}$ and $G = (A H_0 A^\top)^{-1}$.
    \For{$k = 0, 1, 2, \dots, $}
        \State Compute the search direction $d_k$: $d_k = -H_k g_k + H_k A^\top G A H_k g_k$. 
        \State Choose the step size $\eta_k > 0$ satisfying the weak-Wolfe conditions in \eqref{sufficient_decrease} and \eqref{curvature_condition}.
        \State Update the iterate $x_k$: $x_{k+1} = x_k + \eta_k d_k$.
        \State Compute $s_k = x_{k + 1} - x_k$, and $y_k = \nabla f(x_{k + 1}) - \nabla f(x_k)$.
        \State Update the inverse Hessian approximation matrix $H_k$ to $H_{k + 1}$ as defined in \eqref{eq:BFGS_inverse_update}.
    \EndFor
\end{algorithmic}
\end{algorithm}

We observe that in Algorithm~\ref{alg:2}, the calculation of $d_k$ and the update of $H_k$ only require matrix-vector multiplication operations, hence the computational cost per iteration is only $\mathcal{O}(d^2)$ per iteration. The matrix-matrix multiplication operation and the matrix inversion operation only happen once at the first iteration of Algorithm~\ref{alg:2}, i.e.,
\begin{align*}
    H_0 = B_0^{-1}, \qquad G = (A H_0 A^\top)^{-1}.
\end{align*}
The computational cost of matrix inversion of $B_0$ is $O(d^3)$ and the computational expense of the matrix-matrix multiplication and matrix inversion of calculating $G = (A H_0 A^\top)^{-1}$ is $O(pd^2 + p^3)$. In practice, we usually choose $B_0 = cI$ for some positive number $c > 0$, and hence we have $G = c(AA^\top)^{-1}$. In this case, the computational cost of matrix inversion of $B_0$ is $O(1)$ and the cost of matrix-matrix multiplication and matrix inversion of $G = c(AA^\top)^{-1}$ is $O(p^2 d + p^3)$. In many piratical applications, the constraints number $p$ is a constant much smaller and almost independent of the dimension $d$, i.e., $p = O(1)$, and hence, the computational cost of $G = c(AA^\top)^{-1}$ is further reduced to $O(d)$, i.e., it is linear with the dimension $d$.

\section{Non-asymptotic global convergence analysis}\label{sec:analysis}

In this section, we established the global convergence rates of the BFGS method in Algorithm~\ref{alg:2} for linearly equality-constrained optimization problems. As shown above, applying the BFGS method directly to the equality-constrained problem is mathematically equivalent to applying the standard BFGS method to the reduced unconstrained problem~\eqref{eq:reduced}, obtained by eliminating the equality constraints. Consequently, the convergence theory developed for quasi-Newton methods in unconstrained optimization can be directly transferred to the corresponding equality-constrained setting. In particular, both the theoretical convergence behavior and the practical performance of the equality-constrained BFGS method closely mirror those of the standard BFGS method for unconstrained optimization. This equivalence provides a direct bridge between the well-established theory of unconstrained quasi-Newton methods and their counterparts for linearly equality-constrained problems.

In the following theorem, we prove that applying standard quasi-Newton BFGS method to the reduced unconstrained problem \eqref{eq:reduced} is equivalent to the application of BFGS LECO method from Algorithm~\ref{alg:2} applied to the linear equality constrained problem \eqref{eq:problem}.

\begin{theorem}\label{thm:equivalence}
Consider the Algorithm~\ref{alg:2} applied to problem \ref{eq:problem} starting with $x_0$ where $Ax_0 = b$, and $B_0 \in \mathbb{S}^d_{++}$. Suppose we use the standard BFGS method with inexact line search to solve the problem
\[
\min_{z \in \mathbb{R}^{d-p}} \tilde{f}(z) = f(Fz + \tilde{x})
\]
starting with $z_0$ and $\tilde{B}_0$ satisfying the following conditions:
\[
x_0 = Fz_0 + \tilde{x}, \qquad \tilde{B}_0 = F^\top B_0 F,
\]
where $F \in \mathbb{R}^{d \times (d - p)}$ is the null matrix of $A$ with full column rank and $\tilde{x}$ is any vector satisfying that $A\tilde{x} = b$. Then, we have the following equalities for all $k \geq 0$,
\[
x_k = Fz_k + \tilde{x}, \qquad \tilde{B}_k = F^\top B_k F, \qquad f(x_k) = \tilde{f}(z_k).
\]
\end{theorem}

\begin{proof}
Please check appendix~\ref{sec:proof_thm_eq}.
\end{proof}

Notice that in the above theorem, matrix $F$ is fully rank and $B_0$ is positive positive, we have that $\tilde{B}_0 = F^\top B_0 F$ is positive definite. Since function $f$ is convex, all $\tilde{B}_k = F^\top B_k F$ are positive definite. Before we formally presented the convergence rate results, we make the following assumptions for the linear equality constrained optimization problem \ref{eq:problem}.

\begin{assumption}\label{ass1}
The function $f$ is twice differentiable and the gradient of $f$ is Lipschitz continuous with parameter $L > 0$.
\end{assumption}

\begin{assumption}\label{ass2}
The function $f$ is convex and there is constant $\mu > 0$, such that
\[
\left\|
\begin{bmatrix}
\nabla^2 f(x) & A^T \\
A & 0
\end{bmatrix}^{-1}
\right\| \le \frac{1}{\mu}.
\]
\end{assumption}

\begin{assumption}\label{ass3}
The Hessian of $f$ is Lipschitz continuous with parameter $K > 0$, i.e., for $x, y \in \mathbb{R}^{d}$, we have $
\|\nabla^{2}{f(x)} - \nabla^{2}{f(y)}\| \leq K\|x - y\|$.
\end{assumption}

Assumptions~\ref{ass1} and \ref{ass3} about gradient continuity and Hessian smoothness are the common assumptions for objective function in unconstrained optimization problem. Assumption~\ref{ass2} plays the role of the strong convexity assumption. When there are no equality constraints, it reduces to $\|\nabla^2 f(x)^{-1}\| \le \frac{1}{\mu}$, implying that $\nabla^2 f(x) \succeq \mu I$, i.e., the objective function is strongly convex with parameter $\mu > 0$. With equality constraints, Assumption~\ref{ass2} presents that the eigenvalues of the KKT matrix defined in \eqref{eq:feasible-kkt} are bounded away from zero. In the next lemma, we consider the objective function $\tilde{f}$ defined in the reduced form unconstrained problem \eqref{eq:reduced} and show that it inherits analogous regularity properties from the original objective function, including gradient Lipschitz continuity, strong convexity, and Hessian Lipschitz continuity.

\begin{lemma}\label{lemma:ass}
     Consider the function $\tilde{f}(z) = f(Fz + \tilde{x})$ where $F \in \mathbb{R}^{d \times (d - p)}$ is the null matrix of $A$ and $\tilde{x}$ is any vector satisfying that $A\tilde{x} = b$. Suppose that $f$ satisfies the Assumptions~\ref{ass1}, \ref{ass2} and \ref{ass3}, then function $\tilde{f}$ satisfies the following conditions: gradient of $\tilde{f}$ is Lipschitz continuous with parameter $\tilde{L}$, $\tilde{f}$ is strongly convex with parameter $\tilde{\mu}$ and Hessian of $\tilde{f}$ is Lipschitz continuous with parameter $\tilde{K}$ where
     \begin{equation*}
         \tilde{L} = \|F\|^2 L, \qquad \tilde{\mu} = \frac{\sigma_{\min}(F)^2\mu^2}{L}, \qquad \tilde{K} = \|F\|^3 K.
     \end{equation*}
     Moreover, if we choose matrix $F$ as orthogonal matrix, we have $\|F\| = \sigma_{\min}(F) = 1$ and hence,
     \begin{equation*}
         \tilde{L} = L, \qquad \tilde{\mu} = \frac{\mu^2}{L}, \qquad \tilde{K} = K.
     \end{equation*}
\end{lemma}

\begin{proof}
    Please check Appendix~\ref{sec:proof_lemma}.
\end{proof}

\noindent With definition of function parameters from the above Lemma~\ref{lemma:ass}, we define the condition number of the reduced form unconstrained problem \eqref{eq:reduced} as
\begin{equation}
    \tilde{\kappa} := \frac{\tilde{L}}{\tilde{\mu}},
\end{equation}
We use the function $\Psi(A)$ as the measurement of distance between the symmetric positive definite matrix $A \in \mathbb{S}^d_{++}$ and the identity matrix $I$:
\begin{equation}\label{potential_function}
    \Psi(A) := \Tr(A) - d - \log{\Det(A)} \geq 0,.
\end{equation}
Further, for measuring the sub-optimality of the iterates, we define the sequence $C_t$ as
\begin{equation}\label{def:ct}
    C_t := \frac{\tilde{K}}{\tilde{\mu}^{\frac{3}{2}}}\sqrt{2(f(x_t) - f(x_*))}, \qquad \forall t \geq 0,
\end{equation}
Building on the tools introduced before, we can establish explicit global linear convergence rates for BFGS with the Armijo-Wolfe line search applied to linear equality constrained problem, requiring Assumptions~\ref{ass1}, \ref{ass2} and \ref{ass3}. Our proof leverages the equivalence from Theorem~\ref{thm:equivalence}, the modified assumptions from Lemma~\ref{lemma:ass} and the previous global convergence rates from \citep{qiujiang2024quasinewton}. The following theorem presents our global linear convergence rate of BFGS LECO method applied to linear equality constrained problem~\eqref{eq:problem} for any $B_0 \in \mathbb{S}^d_{++}$. 

\begin{theorem}\label{thm:linear_rate}
Suppose Assumptions~\ref{ass1}, \ref{ass2} and \ref{ass3} hold. Let $\{x_t\}_{t\geq 0}$ be the iterates generated by BFGS LECO method from Algorithm~\ref{alg:2} applied to linear equality constrained problem \eqref{eq:problem}. For any initial point $x_0 \in \mathbb{R}^{d}$ satisfying $Ax_0 = b$ and any initial Hessian approximation matrix $B_0 \in \mathbb{S}^d_{++}$, we have the following global linear convergence rate:
\begin{equation}
    \frac{f(x_t) - f(x_*)}{f(x_0) - f(x_*)} \leq \left(1 - e^{-\frac{\Psi(\bar{B}_0)}{t}}\frac{2\alpha(1 - \beta)}{\tilde{\kappa}}\right)^{t}, \quad \forall t \geq 1.
\end{equation}
Moreover, if $ t \geq \Psi(\hat{B}_{0}) + 3C_0\Psi(\bar{B}_0) + \frac{9}{\alpha(1 - \beta)}C_0 \tilde{\kappa}$, we have that
\begin{equation}\label{eq:second_linear_rate}
    \frac{f(x_t) - f(x_*)}{f(x_0) - f(x_*)} \leq \left(1 - \frac{2\alpha(1 - \beta)}{3} \right)^{t},
\end{equation}
where 
\begin{equation}
    \bar{B}_0 = \frac{1}{\tilde{L}}F^\top B_0 F, \qquad \hat{B}_{0} = \nabla^2 \tilde{f}(z_*)^{-\frac{1}{2}} F^\top B_0 F \nabla^2 \tilde{f}(z_*)^{-\frac{1}{2}}.
\end{equation}
\end{theorem}

\begin{proof}
    Please check Appendix~\ref{sec:proof_thm_1}.
\end{proof}

From the above Theorem~\ref{thm:linear_rate}, we observe that the linear convergence rate is determined by the quantity $\Psi(\bar{B}_0)$ and $\Psi(\hat{B}_{0})$. Thus, to simplify our bounds, we consider two different initializations: $B_0 = \tilde{L} I$ and $B_0 = \tilde{\mu} I$. We also assume that the null matrix $F \in \mathbb{R}^{d \times (d - p)}$ is orthogonal, i.e., $F^\top F = I \in \mathbb{R}^{(d - p) \times (d - p)}$.

\begin{corollary}\label{coro:linear_rate}
Suppose Assumptions~\ref{ass1}, \ref{ass2} and \ref{ass3} hold. Let $\{x_t\}_{t\geq 0}$ be the iterates generated by BFGS LECO method from Algorithm~\ref{alg:2} applied to linear equality constrained problem \eqref{eq:problem}. For any initial point $x_0 \in \mathbb{R}^{d}$ satisfying $Ax_0 = b$,
\begin{itemize}
\item If the initial Hessian approximation matrix is set as $B_0 = \tilde{L}I$, then for any $t \geq 1$,
\begin{equation}
    \frac{f(x_t) - f(x_*)}{f(x_0) - f(x_*)} \leq \left(1 - \frac{2\alpha(1 - \beta)}{\tilde{\kappa}}\right)^{t}.
\end{equation}
Moreover, the rate in \eqref{eq:second_linear_rate} holds for $t \geq (d - p)\tilde{\kappa} + \frac{9}{\alpha(1 - \beta)}C_0 \tilde{\kappa}$.
\item  If the initial Hessian approximation matrix is set as $B_0 = \tilde{\mu} I$, then for any $t \geq 1$ we have 
\begin{equation}
\frac{f(x_t) - f(x_*)}{f(x_0) - f(x_*)} \leq (1 - e^{-\frac{(d - p)\log{\tilde{\kappa}}}{t}}\frac{2\alpha(1 - \beta)}{\tilde{\kappa}})^{t}.
\end{equation}
For $t \geq (d - p)\log{\tilde{\kappa}}$, we have that
\begin{equation}
    \frac{f(x_t) - f(x_*)}{f(x_0) - f(x_*)} \leq \left(1 - \frac{2\alpha(1 - \beta)}{3\tilde{\kappa}}\right)^{t}.
\end{equation}
Moreover, the rate in \eqref{eq:second_linear_rate} holds for $t \geq (1 + 3C_0)(d - p)\log{\tilde{\kappa}} + \frac{9}{\alpha(1 - \beta)}C_0 \tilde{\kappa}$.
\end{itemize}
\end{corollary}

\begin{proof}
    Please check Appendix~\ref{sec:proof_corr_1}.
\end{proof}

Similarly, we can prove the global superlinear convergence rate, as presented next.

\begin{theorem}\label{thm:superlinear_rate}
Suppose Assumptions~\ref{ass1}, \ref{ass2} and \ref{ass3} hold. Let $\{x_t\}_{t\geq 0}$ be the iterates generated by BFGS LECO method from Algorithm~\ref{alg:2} applied to linear equality constrained problem \eqref{eq:problem}. For any initial point $x_0 \in \mathbb{R}^{d}$ satisfying $Ax_0 = b$ and any initial Hessian approximation matrix $B_0 \in \mathbb{S}^d_{++}$, we have the following global superlinear convergence rate:
\begin{equation}
    \frac{f(x_t) - f(x_*)}{f(x_0) - f(x_*)} \leq \left(\frac{\delta_7 \Psi(\hat{B}_0) + (\delta_6 + \delta_8 C_0) \Psi(\bar{B}_{0})+ (\frac{3\delta_6}{\alpha(1 - \beta)}\log{\frac{C_0}{\delta_1}} + \frac{3\delta_8}{\alpha(1 - \beta)}C_0)\tilde{\kappa}}{t}\right)^{t},
\end{equation}
where $\{\delta\}_{i = 1}^{8}$ are universal constants defined in Appendix~\ref{sec:proof_thm_2} and
\begin{equation}
    \bar{B}_0 = \frac{1}{\tilde{L}}F^\top B_0 F, \qquad \hat{B}_{0} = \nabla^2 \tilde{f}(z_*)^{-\frac{1}{2}} F^\top B_0 F \nabla^2 \tilde{f}(z_*)^{-\frac{1}{2}}
\end{equation}
\end{theorem}

\begin{proof}
    Please check Appendix~\ref{sec:proof_thm_2}.
\end{proof}

The above result shows a global superlinear convergence rate of the form $\mathcal{O}((\frac{C}{t})^t)$, where $C$ depends on the condition number $\tilde{\kappa}$, the initial weighted distance $C_0$, and the initial Hessian approximation matrix $B_0$. Similar to the linear results, to simplify the expression, we report the above bound for $B_0 = \tilde{L}I$ and $B_0 = \tilde{\mu} I$ where we still assume that the null matrix $F \in \mathbb{R}^{d \times (d - p)}$ is orthogonal.

\begin{corollary}\label{coro:superlinear_rate}
Suppose Assumptions~\ref{ass1}, \ref{ass2} and \ref{ass3} hold. Let $\{x_t\}_{t\geq 0}$ be the iterates generated by BFGS LECO method from Algorithm~\ref{alg:2} applied to linear equality constrained problem \eqref{eq:problem}. For any initial point $x_0 \in \mathbb{R}^{d}$ satisfying $Ax_0 = b$,
\begin{itemize}
\item If we set $B_0 = \tilde{L}I$, then we have
\begin{equation}\label{eq:superlinear_rate_L}
    \frac{f(x_t) - f(x_*)}{f(x_0) - f(x_*)} \leq \left(\frac{\delta_7 (d - p)\tilde{\kappa} + (\frac{3\delta_6}{\alpha(1 - \beta)}\log{\frac{C_0}{\delta_1}} + \frac{3\delta_8}{\alpha(1 - \beta)}C_0)\tilde{\kappa}}{t}\right)^{t}.
\end{equation}
\item If we set $B_0 = \tilde{\mu} I$,  then we have
\begin{equation}\label{eq:superlinear_rate_mu}
    \frac{f(x_t) - f(x_*)}{f(x_0) - f(x_*)} \leq \left(\frac{(\delta_6 + \delta_7 + \delta_8 C_0) (d - p)\log{\tilde{\kappa}} + (\frac{3\delta_6}{\alpha(1 - \beta)}\log{\frac{C_0}{\delta_1}} + \frac{3\delta_8}{\alpha(1 - \beta)}C_0)\tilde{\kappa}}{t}\right)^{t}.
\end{equation}
\end{itemize}
\end{corollary}

\begin{proof}
    Please check Appendix~\ref{sec:proof_corr_2}.
\end{proof}

In summary, we establish global linear and superlinear convergence rates for the BFGS method applied to linearly equality-constrained optimization by demonstrating its mathematical equivalence to the standard BFGS method applied to a reduced unconstrained problem. This equivalence allows the existing convergence theory for unconstrained quasi-Newton methods to be directly extended to the equality-constrained setting. The main differences lie in the problem-dependent parameters: the condition number $\kappa$ is replaced by the modified condition number $\tilde{\kappa} = \frac{\tilde{L}}{\tilde{\mu}}$, while the ambient dimension $d$ is replaced by the reduced dimension $d-p$, where $p$ denotes the number of linear equality constraints. In particular, when $p=0$, the constrained problem reduces to the unconstrained case, and our results recover the global linear and superlinear convergence rates established for unconstrained optimization in \citep{qiujiang2024quasinewton}.

\subsection{Convergence analysis under self-concordance condition}

Although Theorems~\ref{thm:linear_rate}--\ref{thm:superlinear_rate} advance the convergence analysis of quasi-Newton methods for linear equality-constrained optimization, the preceding non-asymptotic guarantees have two major limitations. First, they rely on strong regularity assumptions that may fail in practical settings. For example, logistic regression losses need not be strongly convex, and log-barrier functions generally lack globally Lipschitz-continuous gradients. Second, the convergence rates are not affine invariant, as they depend on problem-dependent constants that change under affine transformations, despite the affine invariance of BFGS itself.

These limitations motivate an affine-invariant convergence theory based on intrinsic properties of the objective function. Recently, \citep{qiujiang2025quasinewton} established explicit superlinear convergence guarantees for BFGS applied to self-concordant functions, addressing both limitations.

In this section, we extend this analysis to BFGS LECO for self-concordant linear equality-constrained problems~\eqref{eq:problem}. While classical BFGS is known to be affine invariant \citep{affine1, affine2}, the following proposition establishes the same property for BFGS LECO in Algorithms~\ref{alg:1} and \ref{alg:2}.

\begin{proposition}\label{BFGS_affine}
    Let the iterations $\{x_t\}_{t=0}^{+\infty}$ be generated by the BFGS LECO algorithm applied to the problem defined in \eqref{eq:problem}. Consider the iterates $\{\dot{x}_t\}_{t=0}^{+\infty}$ produced by applying BFGS LECO method from Algorithm~\ref{alg:2} to the transformed function $\phi(x) = f(Px)$, where $P \in \mathbb{R}^{d \times d}$ is a non-singular matrix. Assume that the initializations satisfy $\dot{x}_0 = P^{-1}x_0$ and $\dot{B}_0 = P^\top B_0 P$. Then, for any $t \geq 0$, the following relationships hold: $\dot{x}_t = P^{-1}x_t$ and $\dot{B}_t = P^\top B_t P$.
\end{proposition}

\begin{proof}
    Please check Appendix~\ref{sec:proof_affine}.
\end{proof}

Next, we state the strong self-concordance assumption:

\begin{assumption}\label{ass_self_concodant}
The objective function $f$ is strictly convex and strongly self-concordant with parameter $M > 0$, i.e., it satisfies that
\begin{equation}
\nabla^2{f(x)} - \nabla^2{f(y)} \preceq M\sqrt{(x - y)^\top\nabla^{2}{f(z)}(x - y)}\nabla^2{f(w)}, \qquad \forall x, y, z, w \in \mathbb{R}^d.
\end{equation}
\end{assumption}

In the following lemma, we show if the original function $f$ is strongly self-concordant with parameter $M$, the reduce function $\tilde{f}$ defined in \eqref{eq:reduced} is also strongly self-concordant with parameter $M$.

\begin{lemma}\label{lemma:concordance}
     Consider the function $\tilde{f}(z) = f(Fz + \tilde{x})$ where $F \in \mathbb{R}^{d \times (d - p)}$ is the null matrix of $A$ and $\tilde{x}$ is any vector satisfying that $A\tilde{x} = b$. Suppose that $f$ satisfies the Assumptions~\ref{ass_self_concodant} with parameter $M$, then function $\tilde{f}$ also satisfies the Assumptions~\ref{ass_self_concodant} with parameter $M$.
\end{lemma}

\begin{proof}
    Please check Appendix~\ref{sec:proof_concordance}.
\end{proof}

We next introduce a common function in self-concordant analysis:
\begin{equation}
    \omega(x) := x - \log{(x + 1)}.
\end{equation}
Notice that $\omega(x)$ is strictly increasing for $x > 0$. Hence, we can define its inverse function $\omega^{-1}(.)$  such that $\omega^{-1}(\omega(x)) = x$  for $x > 0$. It can be verified that \(\omega^{-1}(x)\) is also strictly increasing for \(x > 0\). Further, since \(\omega(x)\) is a convex function, \(\omega^{-1}(x)\) is concave. We use $\omega^{-1}$ to measure sub-optimality of the iterates $\{x_t\}_{t = 0}^{+\infty}$ and define the sequences $\{D_t\}_{t = 0}^{+\infty}$ as
\begin{equation}
    D_t := 2\omega^{-1}\left({M^2}C_t/4\right),
\end{equation} 
where $C_t$ is defined in \eqref{def:ct}. Now, we can prove the global explicit superlinear convergence rate of BFGS applied to the self-concordant linear equality constrained problem.

\begin{theorem}\label{thm:concordance}
Suppose Assumption~\ref{ass_self_concodant} holds. Let $\{x_t\}_{t\geq 0}$ be the iterates generated by BFGS method from Algorithm~\ref{alg:2} applied to linear equality constrained problem \eqref{eq:problem}. For any initial point $x_0 \in \mathbb{R}^{d}$ satisfying $Ax_0 = b$ and any initial Hessian approximation matrix $B_0 \in \mathbb{S}^d_{++}$, we have the following global superlinear convergence rate:
\begin{equation*}
\begin{split}
    \frac{f(x_t) - f(x_*)}{f(x_0) - f(x_*)} \leq  \left(\frac{\varsigma_6 t_0 + \varsigma_7 \Psi(\tilde{B}_0) + \varsigma_8 D_0 (\Psi(\widehat{B}_{0}) + \frac{3(1 + D_0)^2}{\alpha(1 - \beta)})}{t}\right)^{t},
\end{split}
\end{equation*}
where $\{\varsigma\}_{i = 1}^{8}$ are universal constants defined in Appendix~\ref{sec:proof_thm_3} and
\begin{equation}
    \widehat{B}_0 = \frac{\nabla^2 \tilde{f}(z_*)^{-\frac{1}{2}} F^\top B_0 F \nabla^2 \tilde{f}(z_*)^{-\frac{1}{2}}}{1 + D_0}, \qquad 
    \tilde{B}_0 = \nabla^2 \tilde{f}(z_*)^{-\frac{1}{2}} F^\top B_0 F \nabla^2 \tilde{f}(z_*)^{-\frac{1}{2}}.
\end{equation} 
\end{theorem}

\begin{proof}
    Please check Appendix~\ref{sec:proof_thm_3}.
\end{proof}

\section{Numerical experiments}\label{sec:experiment}

In this section, we present numerical experiments to evaluate the empirical performance of the proposed BFGS LECO method (Algorithm~\ref{alg:2}) and illustrate the global linear and superlinear convergence behavior established in Section~\ref{sec:analysis}. In particular, we investigate the influence of the initial Hessian approximation matrix, the problem dimension, and the number of linear equality constraints on the convergence behavior of the proposed method. We also compare its performance with that of the classical equality-constrained Newton method. 

We focus on a hard cubic objective function defined in \citep[Section 5]{hard_cubic}, i.e.,
\begin{equation}
    f(x) = \frac{\alpha}{12}\left(\sum_{i = 1}^{d - 1}g(v_i^\top x - v_{i + 1}^\top x) - \beta v_1^\top x\right) + \frac{\lambda}{2}\|x\|^2,
\end{equation}
and $g: \mathbb{R} \to \mathbb{R}$ is defined as
\begin{equation}
    g(w) =
    \begin{cases}
        \frac{1}{3}|w|^3 & |w| \leq \Delta, \\
        \Delta w^2 - \Delta^2 |w| + \frac{1}{3}\Delta^3  & |w| > \Delta,
    \end{cases}       
\end{equation}
where $\alpha, \beta, \lambda, \Delta \in \mathbb{R}$ are hyper-parameters and $\{v_i\}_{i = 1}^{n}$ are standard orthogonal unit vectors in $\mathbb{R}^{d}$. We randomly generate the equality constrained matrix $A \in \mathbb{R}^{p \times d}$, with $p \leq d$, and $\text{rank}(A) = p$ and the vector $b \in \mathbb{R}^{p}$. 

\begin{figure}[t!]
    \centering
    \subfigure[$d = 100, p = 20$.]{\includegraphics[width=0.45\linewidth]{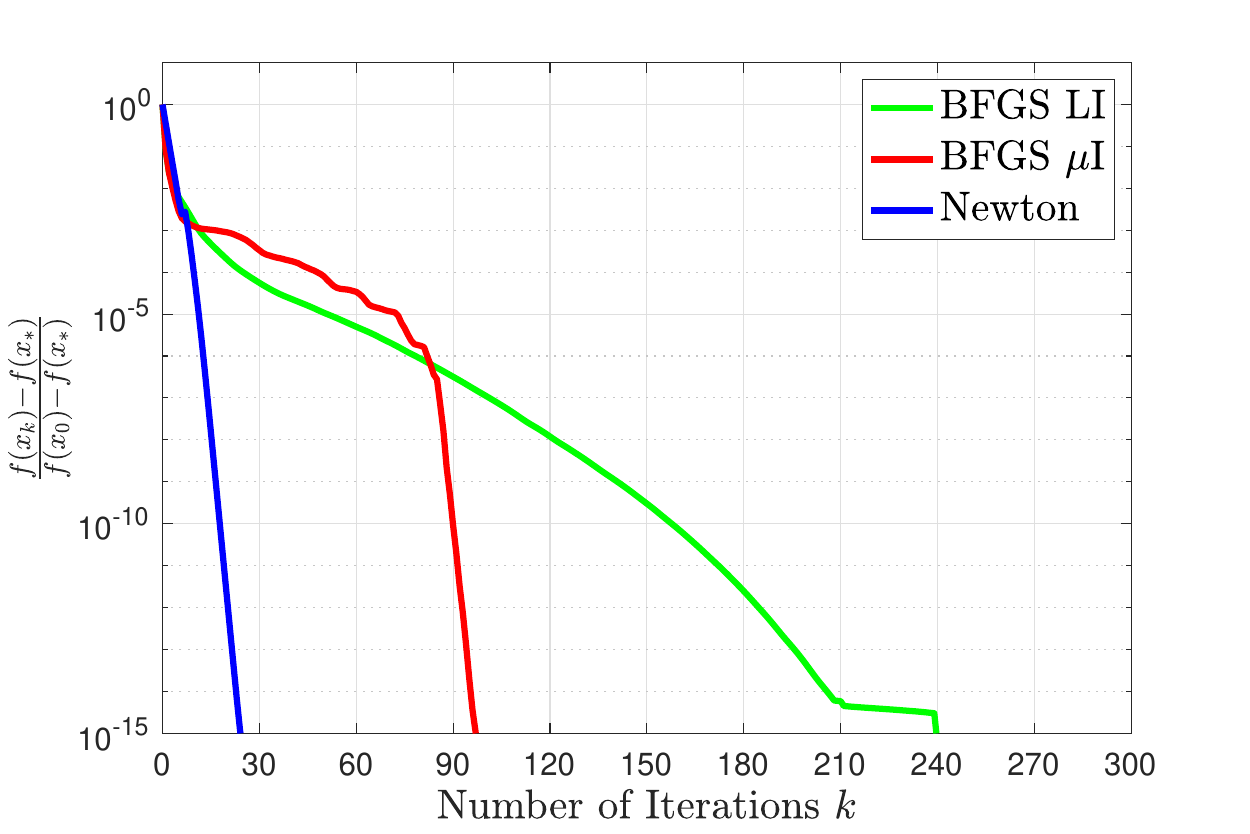}}
    \subfigure[$d = 100, p = 50$.]{\includegraphics[width=0.45\linewidth]{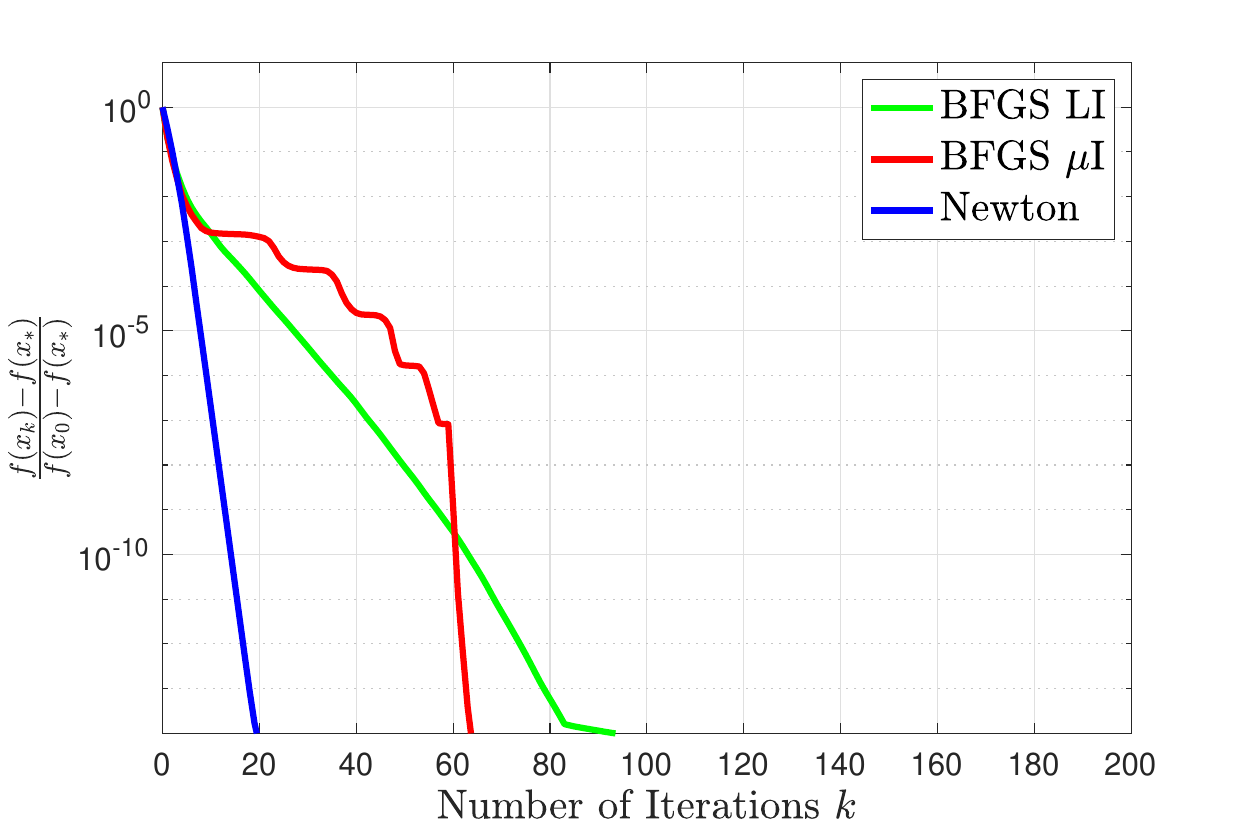}}
    \caption{Convergence rates of BFGS with $B_0 = \tilde{L}I$, $B_0 = \tilde{\mu}I$ and Newton method for solving the linear equality constrained problem with dimension 100.}
    \label{fig:1}
\end{figure}

\begin{figure}[t!]
    \centering
    \subfigure[$d = 200, p = 20$.]{\includegraphics[width=0.45\linewidth]{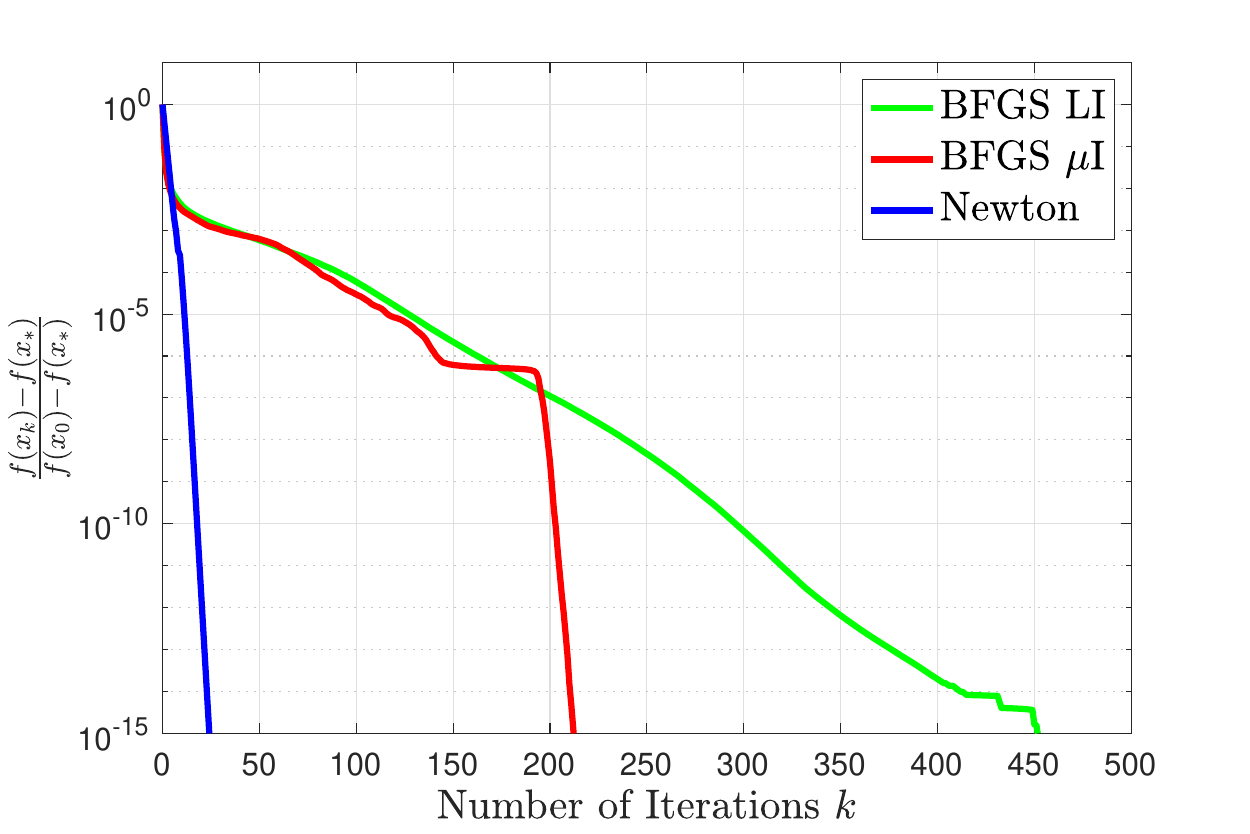}}
    \subfigure[$d = 100, p = 80$.]{\includegraphics[width=0.45\linewidth]{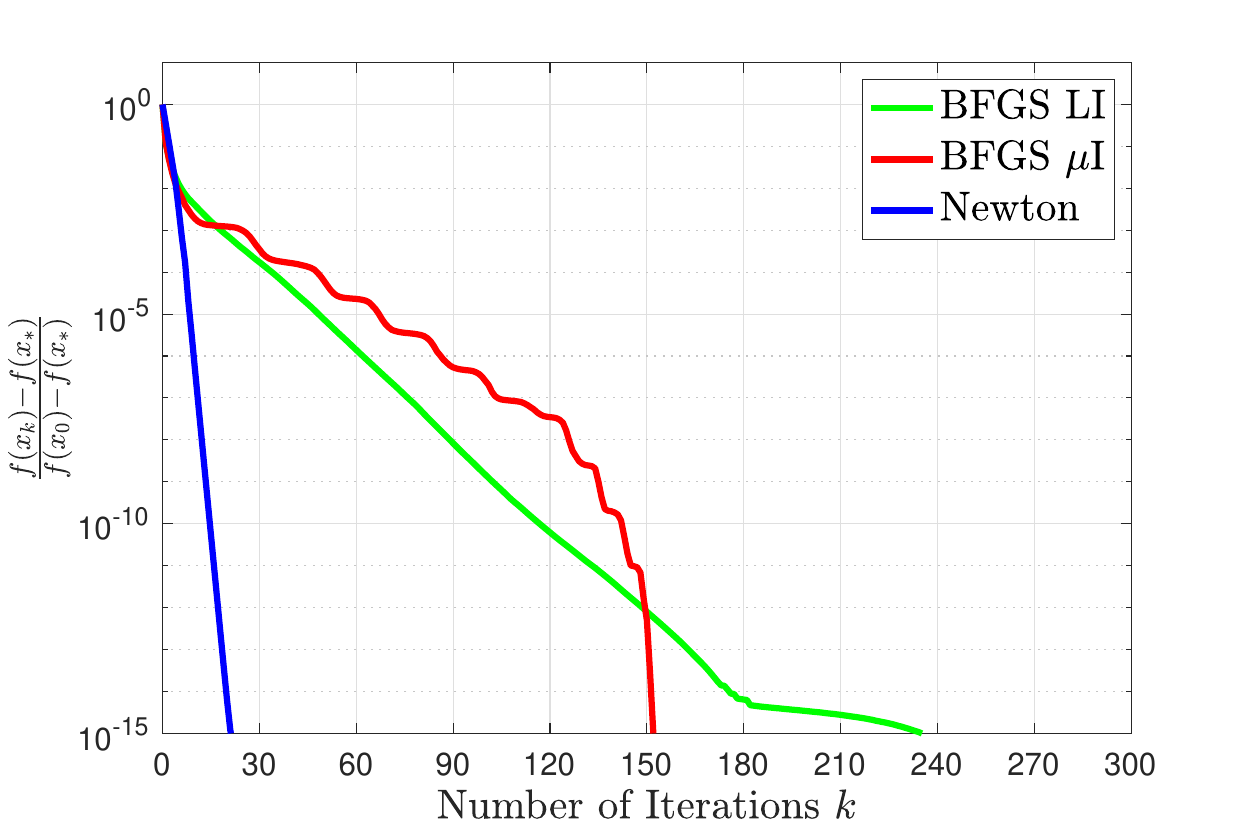}}
    \caption{Convergence rates of BFGS with $B_0 = \tilde{L}I$, $B_0 = \tilde{\mu}I$ and Newton method for solving the linear equality constrained problem with dimension 200.}
    \label{fig:2}
\end{figure}

\begin{figure}[t!]
    \centering
    \subfigure[$d = 500, p = 20$.]{\includegraphics[width=0.45\linewidth]{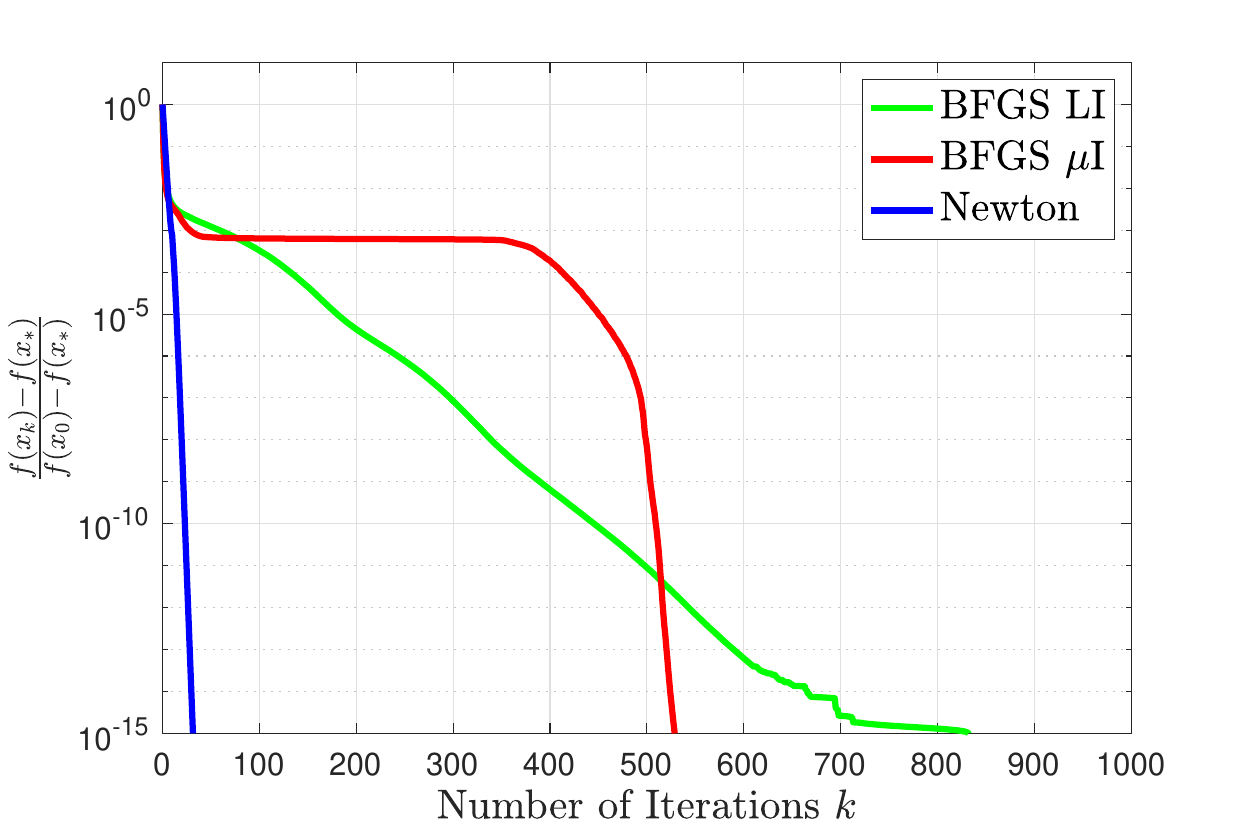}}
    \subfigure[$d = 500, p = 100$.]{\includegraphics[width=0.45\linewidth]{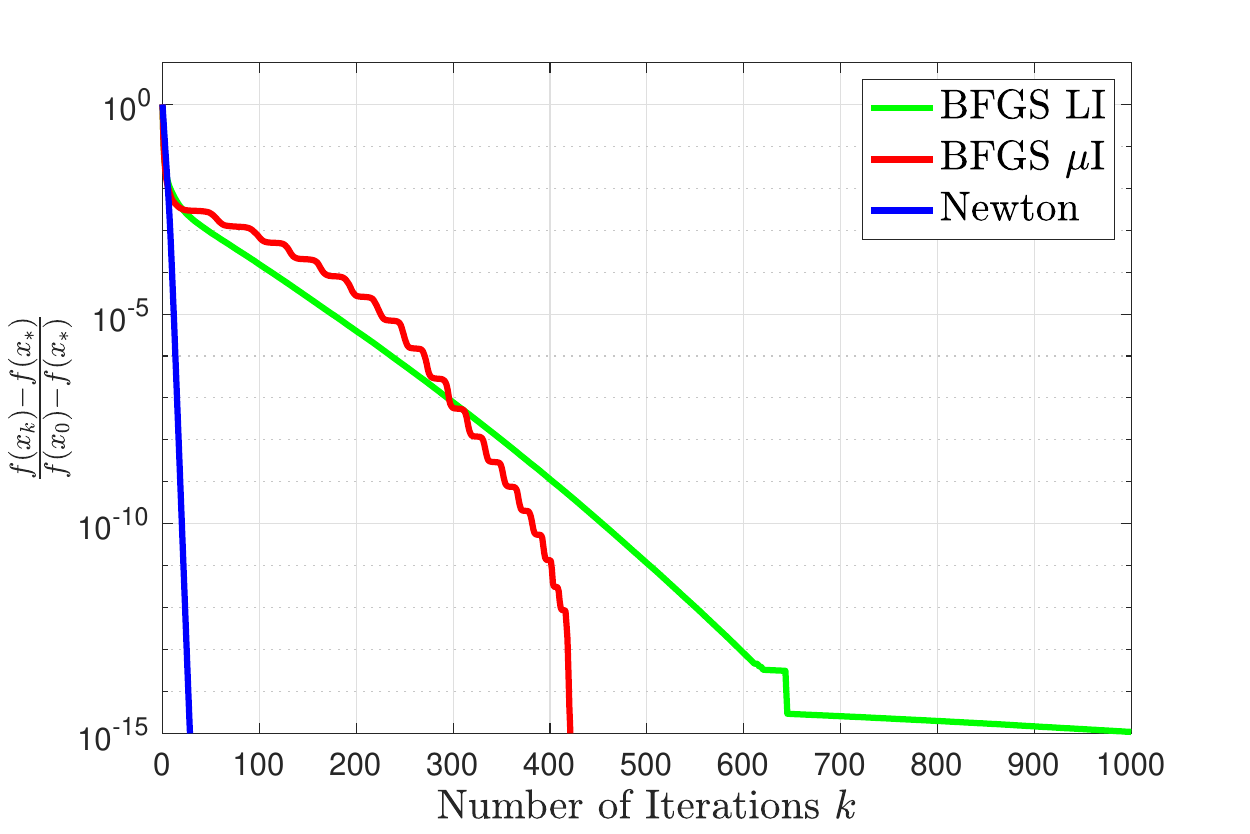}}
    \caption{Convergence rates of BFGS with $B_0 = \tilde{L}I$, $B_0 = \tilde{\mu}I$ and Newton method for solving the linear equality constrained problem with dimension 500.}
    \label{fig:3}
\end{figure}

We compare the following three methods: 1. BFGS LECO (\(B_0=\tilde{L}I\)), the proposed BFGS LECO method from Algorithm~\ref{alg:2}, with the initial Hessian approximation matrix scaled by the gradient Lipschitz parameter $\tilde{L}$. 2. BFGS LECO (\(B_0=\tilde{\mu} I\)), the proposed BFGS LECO method with the initial Hessian approximation matrix scaled by the lower curvature parameter $\tilde{\mu}$. 3. Newton method, the classical equality-constrained Newton method, in which the search direction is obtained by solving the KKT linear system defined in \eqref{eq:feasible-kkt} using the exact Hessian matrix.

For all three methods, the step size is determined by an inexact line search satisfying the Armijo--Wolfe conditions. We initialize all methods at the same feasible point $x_0$ satisfying the linear equality constraints $Ax_0=b$. The numerical results are presented in Figures~\ref{fig:1}, \ref{fig:2}, and \ref{fig:3}, where the horizontal axis represents the number of iterations $k$ and the vertical axis represents the normalized objective function error $\frac{f(x_k)-f(x_*)}{f(x_0)-f(x_*)}$ on a logarithmic scale. We consider different combinations of the problem dimension $d$ and the number of linear equality constraints  $p$ to investigate their influence on the convergence behavior of the proposed method.

Several observations can be drawn from the numerical results. First,  BFGS LECO with $B_0=\tilde{L}I$ generally exhibits faster and more  consistent convergence during the initial and intermediate stages,  but a later and less pronounced transition to superlinear convergence. In contrast, BFGS LECO with $B_0=\tilde{\mu}I$ initially progresses  more slowly but exhibits a sharper transition to superlinear  convergence, achieving high numerical accuracy in fewer iterations across all considered problem configurations.

Interestingly, for $B_0=\tilde{\mu}I$, the transition to superlinear convergence typically occurs after a number of iterations comparable to the reduced problem dimension $d-p$. This observation is qualitatively consistent with our theoretical results in Corollaries~\ref{coro:linear_rate} and \ref{coro:superlinear_rate}.In particular, the bound in \eqref{eq:superlinear_rate_mu} identifies a dimension-dependent term of order $\mathcal{O}((d-p)\log\tilde{\kappa})$ for entering the superlinear convergence regime. This dependence on the reduced dimension, rather than the ambient dimension, reflects the equivalence between BFGS LECO and classical BFGS applied to the reduced unconstrained problem.

Finally, the equality-constrained Newton method consistently requires fewer iterations than both BFGS LECO variants, as expected from its use of exact second-order information. However, Newton's method requires explicit Hessian evaluations and KKT linear system solves at each iteration, whereas BFGS LECO, after initialization, involves only matrix-vector multiplications and low-rank matrix updates. This computational advantage makes BFGS LECO a promising alternative for large-scale equality-constrained optimization problems.

\section{Conclusions}\label{sec:conclusion}

In this paper, we developed a BFGS-type quasi-Newton method with an inexact line search for convex optimization with linear equality constraints. The proposed method operates directly on the constrained problem using only first-order gradient information and matrix-vector multiplications, avoiding explicit Hessian evaluations and linear system solves.

We established explicit non-asymptotic global linear and superlinear convergence rates under gradient Lipschitz continuity, strong convexity of the KKT matrix, and Hessian Lipschitz continuity, and extended our analysis to self-concordant objective functions. To the best of our knowledge, these results provide the first explicit non-asymptotic global superlinear convergence guarantees for a quasi-Newton method in constrained convex optimization.

Our theoretical and numerical results demonstrate that the characteristic superlinear convergence behavior of classical BFGS can be retained under linear equality constraints without the computationally expensive operations required by Newton's method. An important direction for future research is to extend our framework and non-asymptotic convergence analysis to convex inequality-constrained optimization through interior-point and primal-dual quasi-Newton methods.

\section*{Acknowledgment}

We would like to express our sincere gratitude to Rafał Wrona for his insightful suggestions and valuable advice regarding several aspects of the theoretical analysis developed in this paper. His constructive feedback has helped improve the clarity, rigor, and presentation of our theoretical results.

\bibliographystyle{plain}
\bibliography{refs}

\appendix

\section{Proofs}

\subsection{Proof of Update of matrix \texorpdfstring{$G_k$}{Lg}}\label{sec:app1}

Notice that we have 
\begin{align*}
    H_{k + 1} = H_k + \frac{y_k^\top H_k y_k}{(s_k^\top y_k)^2} s_k s_k^\top - \frac{H_k y_k s_k^\top + s_k y_k^\top H_k}{s_k^\top y_k}.
\end{align*}
Therefore, we obtain that
\begin{align*}
G_{k+1} &= \left(A B_{k+1}^{-1} A^\top\right)^{-1} = \left(A H_{k+1} A^\top\right)^{-1} \\
&= \left[ A \cdot \left( H_k + \frac{y_k^\top H_k y_k}{(s_k^\top y_k)^2} s_k s_k^\top - \frac{H_k y_k s_k^\top + s_k y_k^\top H_k}{s_k^\top y_k} \right) \cdot A^\top \right]^{-1} \\
&= \left[ A H_k A^\top + \frac{1}{(s_k^\top y_k)^2}
\begin{pmatrix} A s_k, & A H_k y_k \end{pmatrix}
\begin{pmatrix} s_k^\top y_k + y_k^\top H_k y_k & -s_k^\top y_k \\ -s_k^\top y_k & 0 \end{pmatrix}
\begin{pmatrix} s_k^\top A^\top \\ y_k^\top H_k A^\top \end{pmatrix}
\right]^{-1}.
\end{align*}
Recall the Woodbury Matrix Identity:
\begin{align*}
\left(W + UCV\right)^{-1} = W^{-1} - W^{-1} U \left(C^{-1} + V W^{-1} U\right)^{-1} V W^{-1}.
\end{align*}
Then, using the following notations:
\begin{align*}
W = A H_k A^\top, \quad
U = \begin{pmatrix} A s_k, & A H_k y_k \end{pmatrix}, \quad
V = U^\top,
\end{align*}
\begin{align*}
C = \frac{1}{(s_k^\top y_k)^2}
\begin{pmatrix} s_k^\top y_k + y_k^\top H_k y_k & -s_k^\top y_k \\ -s_k^\top y_k & 0 \end{pmatrix}.
\end{align*}
We obtain that 
\begin{align*}
G_{k+1} = \left(AH_{k+1}A^\top\right)^{-1} \nonumber = W^{-1} - W^{-1}U \left(C^{-1}+VW^{-1}U\right)^{-1}VW^{-1}.
\end{align*}
Since $W=AH_kA^\top$, we have $W^{-1}=G_k$. Therefore,
\begin{equation}
G_{k+1} = G_k - G_kU\left(C^{-1}+U^\top G_kU\right)^{-1}U^\top G_k.
\label{eq:G_woodbury}
\end{equation}
For notational simplicity, define
\[
\alpha_k:=s_k^\top y_k,
\qquad
\beta_k:=y_k^\top H_k y_k.
\]
Then
\[
C
=
\frac{1}{\alpha_k^2}
\begin{pmatrix}
\alpha_k+\beta_k & -\alpha_k\\
-\alpha_k & 0
\end{pmatrix}.
\]
A direct calculation gives
\[
\begin{pmatrix}
\alpha_k+\beta_k & -\alpha_k\\
-\alpha_k & 0
\end{pmatrix}^{-1}
=
\begin{pmatrix}
0 & -\dfrac{1}{\alpha_k}\\[2mm]
-\dfrac{1}{\alpha_k}
&
-\dfrac{\alpha_k+\beta_k}{\alpha_k^2}
\end{pmatrix},
\]
and hence
\begin{equation}
C^{-1}
=
\begin{pmatrix}
0 & -\alpha_k\\
-\alpha_k & -(\alpha_k+\beta_k)
\end{pmatrix}.
\label{eq:C_inverse}
\end{equation}
On the other hand, recalling that
\[
U=
\begin{pmatrix}
As_k & AH_ky_k
\end{pmatrix},
\]
we have that
\begin{align}
U^\top G_kU
=
\begin{pmatrix}
s_k^\top A^\top G_kAs_k
&
s_k^\top A^\top G_kAH_ky_k
\\
y_k^\top H_kA^\top G_kAs_k
&
y_k^\top H_kA^\top G_kAH_ky_k
\end{pmatrix}.
\end{align}
Define the followin notations:
\begin{align}
p_k
&:=
s_k^\top A^\top G_kAs_k,
\\
q_k
&:=
s_k^\top A^\top G_kAH_ky_k,
\\
r_k
&:=
y_k^\top H_kA^\top G_kAH_ky_k.
\end{align}
Since all the matrices involved are symmetric,
\[
y_k^\top H_kA^\top G_kAs_k=q_k.
\]
Consequently, we have that
\begin{equation}
C^{-1}+U^\top G_kU
=
\begin{pmatrix}
p_k & q_k-\alpha_k\\
q_k-\alpha_k & r_k-\alpha_k-\beta_k
\end{pmatrix}.
\label{eq:small_matrix}
\end{equation}
We denote that
\begin{equation}
D_k
:=
p_k(r_k-\alpha_k-\beta_k)
-
(q_k-\alpha_k)^2.
\label{eq:Dk}
\end{equation}
It follows that
\begin{equation}
\left(
C^{-1}+U^\top G_kU
\right)^{-1}
=
\frac{1}{D_k}
\begin{pmatrix}
r_k-\alpha_k-\beta_k
&
-(q_k-\alpha_k)
\\
-(q_k-\alpha_k)
&
p_k
\end{pmatrix}.
\label{eq:small_matrix_inverse}
\end{equation}
Notice that we have
\[
u_k = G_kAs_k,
\qquad
v_k = AH_ky_k.
\]
Substituting \eqref{eq:small_matrix_inverse} into
\eqref{eq:G_woodbury}, we obtain
\begin{align}
G_{k+1}
=
G_k
-
\frac{1}{D_k}
\Big[
&
(r_k-\alpha_k-\beta_k)u_ku_k^\top
\nonumber\\
&
 + (\alpha_k - q_k)
\left(
u_kv_k^\top G_k + G_kv_ku_k^\top
\right)
+
p_kG_kv_kv_k^\top G_k
\Big].
\label{eq:G_update}
\end{align}
Equivalently, substituting
\[
\alpha_k=s_k^\top y_k,
\qquad
\beta_k=y_k^\top H_ky_k,
\]
we arrive at
\begin{align}
G_{k+1}
=
G_k
-
\frac{1}{D_k}
\Big[
&
\left(
r_k-y_k^\top H_ky_k-s_k^\top y_k
\right)
u_ku_k^\top
\nonumber\\
&
+
\left(
s_k^\top y_k - q_k
\right)
\left(
u_kv_k^\top G_k + G_k v_ku_k^\top
\right)
+
p_kG_kv_kv_k^\top G_k
\Big],
\end{align}
where
\begin{align}
D_k
=
p_k
\left(
r_k-s_k^\top y_k-y_k^\top H_ky_k
\right)
-
\left(
q_k-s_k^\top y_k
\right)^2.
\end{align}
This is exactly the update of $G_k$ defined in \eqref{eq:G}:
\begin{equation}
    \begin{split}
        & G_{k+1} = G_k - \frac{1}{s_k^\top A^\top u_k \left(v_k^\top G_k v_k - s_k^\top y_k - y_k^\top H_k y_k\right) - \left(u_k^\top v_k - s_k^\top y_k\right)^2 }\\
        & [(v_k^\top G_k v_k - y_k^\top H_k y_k - s_k^\top y_k) u_k u_k^\top + (s_k^\top y_k - u_k^\top v_k)(u_k v_k^\top G_k + G_k v_k u_k^\top) \\
        & + s_k^\top A^\top u_k \, G_k v_k v_k^\top G_k ],
    \end{split}
\end{equation}

\subsection{Proof of Theorem~\ref{thm:equivalence}}\label{sec:proof_thm_eq}

We use induction to prove the theorem. The result holds for $k = 0$. Suppose the result holds for $k = t$, we have that
\[
x_t = Fz_t + \tilde{x}, \qquad \tilde{B}_t = F^\top B_t F.
\]
Notice that
\[
\nabla \tilde{f}(z_t) = F^\top \nabla f(Fz_t + \tilde{x}) = F^\top \nabla f(x_t).
\]
We obtain that
\[
\tilde{d}_t = -\tilde{B}_t^{-1} \nabla \tilde{f}(z_t) = -(F^\top B_t F)^{-1} F^\top \nabla f(x_t).
\]
We define that
\begin{equation}\label{def:d}
    d_t := F\tilde{d}_t = -F(F^\top B_t F)^{-1} F^\top \nabla f(x_t),
\end{equation}
\begin{equation}\label{def:w}
    w_t := -(AA^\top)^{-1} A \left(\nabla f(x_t) + B_t d_t\right).
\end{equation}
We have that
\[
\begin{bmatrix} F^\top \\ A \end{bmatrix}
\left(B_t d_t + A^\top w_t + \nabla f(x_t)\right)
=
\begin{bmatrix}
F^\top B_t d_t + F^\top A^\top w_t + F^\top \nabla f(x_t) \\
A B_t d_t + A A^\top w_t + A \nabla f(x_t)
\end{bmatrix}.
\]
\[
=
\begin{bmatrix}
-F^\top B_t F \cdot (F^\top B_t F)^{-1} \cdot F^\top \nabla f(x_t) + F^\top \nabla f(x_t) \\
A B_t d_t - (AA^\top) \cdot (AA^\top)^{-1} \cdot A(\nabla f(x_t) + B_t d_t) + A \nabla f(x_t)
\end{bmatrix}
= 0.
\]
Since $\begin{bmatrix} F^\top \\ A \end{bmatrix}$ is full-rank and non-singular, we obtain that
\[
B_t d_t + A^\top w_t + \nabla f(x_t) = 0
\]
Notice that $A d_t = 0$ since $AF = 0$. Combing the condition that $A d_t = 0$ and $B_t d_t + A^\top w_t + \nabla f(x_t) = 0$, we prove the following equation:
\[
\begin{bmatrix} B_t & A^\top \\ A & 0 \end{bmatrix}
\begin{bmatrix} d_t \\ w_t \end{bmatrix}
=
\begin{bmatrix} -\nabla f(x_t) \\ 0 \end{bmatrix}.
\]
Therefore, $d_t$ and $w_t$ defined in \eqref{def:d} and \eqref{def:w} satisfied the linear equality in \eqref{eq:bfgs-kkt} from Algorithm~\ref{alg:1}. Hence, we have that
\[
    x_{t+1} = x_t + \eta_t d_t.
\]
Now we consider the step size $\eta_t$ which obeys the first line search condition \eqref{sufficient_decrease},
\[
f(x_t + \eta_t d_t) \leq f(x_t) + \alpha \eta_t \nabla f(x_t)^\top \cdot d_t.
\]
Then we have that
\begin{align*}
& \tilde{f}(z_t + \eta_t \tilde{d}_t) \\
&= f\!\left(F(z_t + \eta_t \tilde{d}_t) + \tilde{x}\right)
= f\!\left(Fz_t + \tilde{x} + \eta_t F\tilde{d}_t\right)
= f(x_t + \eta_t d_t) \\
&\leq f(x_t) + \alpha \eta_t \nabla f(x_t)^\top \cdot d_t
= f(Fz_t + \tilde{x}) + \alpha \eta_t \nabla f(x_t)^\top \cdot F\tilde{d}_t \\
&= \tilde{f}(z_t) + \alpha \eta_t (F^\top \nabla f(x_t))^\top \cdot \tilde{d}_t
= \tilde{f}(z_t) + \alpha \eta_t \nabla \tilde{f}(z_t)^\top \cdot \tilde{d}_t.
\end{align*}
Similarly, suppose $\eta_t$ obeys the second line search condition \eqref{curvature_condition},
\[
\nabla f(x_t + \eta_t d_t)^\top \cdot d_t \geq \beta \nabla f(x_t)^\top \cdot d_t.
\]
Then we have that
\begin{align*}
& \nabla \tilde{f}(z_t + \eta_t \tilde{d}_t)^\top \cdot \tilde{d}_t \\
&= \left(F^\top \nabla f\!\left(F(z_t + \eta_t \tilde{d}_t) + \tilde{x}\right)\right)^\top \cdot \tilde{d}_t \\
&= \nabla f\!\left(Fz_t + \tilde{x} + \eta_t F\tilde{d}_t\right)^\top \cdot F\tilde{d}_t
= \nabla f(x_t + \eta_t d_t)^\top \cdot d_t \\
&\geq \beta \nabla f(x_t)^\top \cdot d_t
= \beta \nabla f(x_t)^\top \cdot F\tilde{d}_t
= \beta \left(F^\top \nabla f(x_t)\right)^\top \cdot \tilde{d}_t
= \beta \nabla \tilde{f}(z_t)^\top \cdot \tilde{d}_t.
\end{align*}
Hence, if $\eta_t$ satisfied the line search conditions \eqref{sufficient_decrease} and \eqref{curvature_condition} for $f(x_t)$, it will also be satisfied the line search conditions for $\tilde{f}(z_t)$. Hence, we hvae that
\[
z_{t + 1} = z_t + \eta_t \tilde{d}_t, 
\]
Therefore, we prove that
\[
x_{t+1} = x_t + \eta_t d_t = Fz_t + \tilde{x} + \eta_t F\tilde{d}_t
= F\!\left(z_t + \eta_t \tilde{d}_t\right) + \tilde{x} = Fz_{t+1} + \tilde{x}.
\]
Moreover, we have that
\begin{align*}
\tilde{B}_{t+1}
&= \tilde{B}_t - \frac{\tilde{B}_t \tilde{s}_t \tilde{s}_t^\top \tilde{B}_t}{\tilde{s}_t^\top \tilde{B}_t \tilde{s}_t} + \frac{\tilde{y}_t \tilde{y}_t^\top}{\tilde{s}_t^\top \tilde{y}_t} \\
&= F^\top B_t F - \frac{F^\top B_t F \tilde{s}_t \tilde{s}_t^\top F^\top B_t F}{\tilde{s}_t^\top F^\top B_t F \tilde{s}_t} + \frac{\tilde{y}_t \tilde{y}_t^\top}{\tilde{s}_t^\top \tilde{y}_t} \\
&= F^\top \!\left(B_t - \frac{B_t s_t s_t^\top B_t}{s_t^\top B_t s_t} + \frac{y_t y_t^\top}{s_t^\top y_t}\right) F
= F^\top B_{t+1} F.
\end{align*}
This is because:
\[
s_t = x_{t+1} - x_t = F(z_{t+1} - z_t) = F\tilde{s}_t,
\]
\[
\tilde{y}_t = \nabla \tilde{f}(z_{t+1}) - \nabla \tilde{f}(z_t) = F^\top \nabla f(x_{t+1}) - F^\top \nabla f(x_t) = F^\top y_t.
\]
Hence, we have proven that the following conditions hold for $k = t + 1$,
\[
x_{t+1} = Fz_{t+1} + \tilde{x}, \qquad \tilde{B}_{t+1} = F^\top B_{t+1} F, \qquad f(x_{t + 1}) = f(Fz_{t + 1} + \tilde{x}) = \tilde{f}(z_{t + 1})
\]
Therefore, we have proven the result using induction.

\subsection{Proof of Lemma~\ref{lemma:ass}}\label{sec:proof_lemma}

We observe that
\[
\nabla^2 \tilde{f}(z) = F^\top \nabla^2 {f}(z) F \preceq L \|F\|^2I
\]
\begin{align*}
    & \|\nabla^2 \tilde{f}(z) - \nabla^2 \tilde{f}(\tilde{z})\|_2 = \| F^\top ( \nabla^2 f(Fz + \tilde{x}) - \nabla^2 f(F\tilde{z} + \tilde{x}) ) F\|_2 \\
    & \le \|F\|^2\|\nabla^2 f(Fz + \tilde{x}) - \nabla^2 f(F\tilde{z} + \tilde{x}) \| \le  K \|F\|^2\|Fz - F\tilde{z}\|_2 \le K \|F\|^3\|z - \tilde{z}\|_2.
\end{align*}
Hence, we prove that 
\[
\nabla^2 \tilde{f}(z) \preceq \tilde{L} I
\]
\[
\|\nabla^2 \tilde{f}(z) - \nabla^2 \tilde{f}(\tilde{z})\|_2 \le \tilde{K} \|z - \tilde{z}\|_2.
\]
where $\tilde{L} = \|F\|^2 L$ and $\tilde{K} = \|F\|^3 K$. We now prove that
\[
\nabla^2 \tilde{f}(z) \succeq \tilde{\mu} I, \qquad \tilde{\mu} = \frac{\sigma_{\min}(F)^2\mu^2}{L}.
\]
Let $H = \nabla^2 f(x)$. Suppose $F^T H F \not\succeq \tilde{\mu}I$. Then there exists $u$ with $\|u\|_2 = 1$ such that
\[
u^T F^T H F u < \tilde{\mu}.
\]
This implies that
\[
\|H^{1/2} F u\|_2 < \sqrt{\tilde{\mu}}.
\]
Using $AF = 0$, we have that
\[
\begin{bmatrix}
H & A^T \\
A & 0
\end{bmatrix}
\begin{bmatrix}
F u \\
0
\end{bmatrix}
=
\begin{bmatrix}
H F u \\
0
\end{bmatrix}.
\]
Therefore, we obtain that
\[
\left\|
\begin{bmatrix}
H & A^T \\
A & 0
\end{bmatrix}^{-1}
\right\|
\ge
\frac{\|F u\|_2}{\|H F u\|}.
\]
Using condition of $\|H^{1/2} F u\| < \sqrt{\tilde{\mu}}$ and $\|H\| \leq L$ from Assumption~\ref{ass1}, we have that
\[
\|F u\|_2 \ge \sigma_{\min}(F),
\quad
\|H F u\| \le \|H^{1/2}\| \|H^{1/2} F u\| < \sqrt{L} \sqrt{\tilde{\mu}},
\]
Hence, we get that
\[
\left\|
\begin{bmatrix}
\nabla^2 f(x) & A^T \\
A & 0
\end{bmatrix}^{-1}
\right\|
=
\left\|
\begin{bmatrix}
H & A^T \\
A & 0
\end{bmatrix}^{-1}
\right\|
\ge
\frac{\|F u\|_2}{\|H F u\|} > \frac{\sigma_{\min}(F)}{\sqrt{L}\sqrt{\tilde{\mu}}} = \frac{1}{\mu},
\]
This is a contradiction with the Assumption~\ref{ass2}:
\[
\left\|
\begin{bmatrix}
\nabla^2 f(x) & A^T \\
A & 0
\end{bmatrix}^{-1}
\right\| \le \frac{1}{\mu}.
\]
Therefore, we proved the lemma.

\subsection{Proof of Theorem~\ref{thm:linear_rate}}\label{sec:proof_thm_1}

We consider the following unconstrained convex minimization problem 
\begin{equation}\label{objective_function}
    \min_{x \in \mathbb{R}^d} f(x),
\end{equation}
The following assumptions of function $f$ hold:
\begin{assumption}\label{ass_str_cvx}
The function $f$ is twice differentiable and strongly convex with parameter $\mu > 0$.
\end{assumption}
\begin{assumption}\label{ass_smooth}
The gradient of $f$ is Lipschitz continuous with parameter $L > 0$.
\end{assumption}
\begin{assumption}\label{ass_Hess_lip}
The Hessian of $f$ is Lipschitz continuous with parameter $M > 0$, i.e., for $x, y \in \mathbb{R}^{d}$, we have $
\|\nabla^{2}{f(x)} - \nabla^{2}{f(y)}\| \leq M\|x - y\|$.
\end{assumption}
From Theorem~\ref{thm:equivalence} we know that solving linear equality constrained Problem~\eqref{eq:problem} by BFGS LECO method in Algorithm~\ref{alg:2} is equivalent to solving unconstrained Problem~\eqref{eq:reduced} by classical BFGS method. From Lemma~\ref{lemma:ass} we know that Problem~\eqref{eq:reduced} satisfied Assumptions~\ref{ass_str_cvx}, \ref{ass_smooth} and \ref{ass_Hess_lip} with
\begin{equation*}
    \tilde{L} = \|F\|^2 L, \qquad \tilde{\mu} = \frac{\sigma_{\min}(F)^2\mu^2}{L}, \qquad \tilde{K} = \|F\|^2 K.
\end{equation*}
Therefore, Theorem~\ref{thm:linear_rate} hold by directly applying Theorem 4.1 and Theorem 5.2 from \cite{qiujiang2024quasinewton}.

\subsection{Proof of Corollary~\ref{coro:linear_rate}}\label{sec:proof_corr_1}

Notice that the null matrix $F \in \mathbb{R}^{d \times (d - p)}$ is orthogonal, i.e., $F^\top F = I \in \mathbb{R}^{(d - p) \times (d - p)}$. Hence, when $B_0 = \tilde{L}I$, we have 
$$\hat{B_0} = \frac{1}{\tilde{L}}F^\top B_0F =\frac{1}{\tilde{L}}\tilde{L}F^\top F = I$$ and 
$$\hat{B_0} = \nabla^2 \tilde{f}(z_*)^{-\frac{1}{2}} F^\top B_0 F \nabla^2 \tilde{f}(z_*)^{-\frac{1}{2}} = \tilde{L}\nabla^2 \tilde{f}(z_*)^{-\frac{1}{2}} F^\top F \nabla^2 \tilde{f}(z_*)^{-\frac{1}{2}} = \tilde{L}\nabla^2{f(z_*)}^{-1}.$$ 
When $B_0 = \tilde{\mu}I$, we have 
$$\hat{B_0} = \frac{1}{\tilde{L}}\tilde{\mu}F^\top F = \frac{1}{\tilde{\kappa}}I$$ 
and 
$$\hat{B_0} = \tilde{\mu}\nabla^2{f(z_*)}^{-1}$$
From Theorem~\ref{thm:equivalence} we know that solving linear equality constrained Problem~\eqref{eq:problem} by BFGS LECO method in Algorithm~\ref{alg:2} is equivalent to solving unconstrained Problem~\eqref{eq:reduced} by classical BFGS method. Therefore, Corollary~\ref{coro:linear_rate} hold by directly applying Corollary 4.2 and Corollary 5.3 from \cite{qiujiang2024quasinewton}.

\subsection{Proof of Theorem~\ref{thm:superlinear_rate}}\label{sec:proof_thm_2}

We define the universal constants $\{\delta\}_{i = 1}^{8}$ as
\begin{equation*}
    \delta_1\! :=\! \min\left\{\frac{1}{6}, \sqrt{2(1 - \alpha)}-\! 1, \frac{1}{\sqrt{1 - \beta}} -\! 1\right\}\!, \qquad  \delta_2 := \max\{\frac{7}{8}, \frac{1}{\sqrt{2(1 - \alpha)}}\},
\end{equation*}
\begin{equation*}
    \delta_{3} := \frac{1}{\sqrt{1 - \beta}} \qquad \delta_{4} := \frac{1}{\min\{\omega(\delta_2 - 1), \omega(\delta_3 - 1)\}},
\end{equation*}
\begin{equation*}
    \delta_5 \!:=\! \frac{\max\{2 + \frac{2}{\delta_2}, 4\delta_3\}}{2\delta_2 - 1 - \delta_1}, \qquad \delta_6 \!:=\! \log{\frac{1}{2\alpha(1\! -\! \beta)}},
\end{equation*}
\begin{equation*}
    \delta_7 \!:=\! 1 + \delta_4\delta_6 + \delta_5, \qquad \delta_8\! :=\! 1+2 \delta_7+ \frac{2\delta_2 \!-\! \delta_1 \!-\! \log{\delta_2}}{2\delta_2 \!- \!1 \!-\! \delta_1}.
\end{equation*}
Notice that we define function $\omega(x) = x - \log(1 + x) $ for any $x > -1$. From Theorem~\ref{thm:equivalence} we know that solving linear equality constrained Problem~\eqref{eq:problem} by BFGS LECO method in Algorithm~\ref{alg:2} is equivalent to solving unconstrained Problem~\eqref{eq:reduced} by classical BFGS method. Therefore, Theorem~\ref{thm:linear_rate} hold by directly applying Theorem 4.1 and Theorem 6.4 from \cite{qiujiang2024quasinewton}.

\subsection{Proof of Corollary~\ref{coro:superlinear_rate}}\label{sec:proof_corr_2}

Notice that the null matrix $F \in \mathbb{R}^{d \times (d - p)}$ is orthogonal, i.e., $F^\top F = I \in \mathbb{R}^{(d - p) \times (d - p)}$. Hence, when $B_0 = \tilde{L}I$, we have $\hat{B_0} = \frac{1}{\tilde{L}}F^\top B_0F =\frac{1}{\tilde{L}}\tilde{L}F^\top F = I$ and 
$$
\hat{B_0} = \nabla^2 \tilde{f}(z_*)^{-\frac{1}{2}} F^\top B_0 F \nabla^2 \tilde{f}(z_*)^{-\frac{1}{2}} = \tilde{L}\nabla^2 \tilde{f}(z_*)^{-\frac{1}{2}} F^\top F \nabla^2 \tilde{f}(z_*)^{-\frac{1}{2}} = \tilde{L}\nabla^2{f(z_*)}^{-1}.
$$ 
When $B_0 = \tilde{\mu}I$, we have $\hat{B_0} = \frac{1}{\tilde{L}}\tilde{\mu}F^\top F = \frac{1}{\tilde{\kappa}}I$ and $\hat{B_0} = \tilde{\mu}\nabla^2{f(z_*)}^{-1}$. From Theorem~\ref{thm:equivalence} we know that solving linear equality constrained Problem~\eqref{eq:problem} by BFGS LECO method in Algorithm~\ref{alg:2} is equivalent to solving unconstrained Problem~\eqref{eq:reduced} by classical BFGS method. Therefore, Corollary~\ref{coro:superlinear_rate} hold by directly applying Corollary 6.5 from \cite{qiujiang2024quasinewton}.

\subsection{Proof of Proposition~\ref{BFGS_affine}}\label{sec:proof_affine}

We use induction to prove that $x_t = P\dot{x}_t$ and $B_t = (P^{-1})^\top \dot{B}_t P^{-1}$ for any $t \geq 0$. Notice that when $t = 0$, we already have that $x_0 = P\dot{x}_0$ and $B_0 = (P^{-1})^\top \dot{B}_0 P^{-1}$ since $\dot{x}_0 = P^{-1}x_0$ and $\dot{B}_0 = P^\top B_0 P$ where $P$ is non-singular. Suppose that the conditions hold for $t = k$ with $k \geq 0$, i.e., $x_k = P\dot{x}_k$ and $B_k = (P^{-1})^\top \dot{B}_k P^{-1}$. We consider the case $t = k + 1$. Notice that we have
\begin{equation}
\begin{bmatrix} B_k & A^T\\ A & 0 \end{bmatrix} \begin{bmatrix} d_k\\ w_k \end{bmatrix} = - \begin{bmatrix} \nabla f(x_k)\\ 0 
\end{bmatrix},
\end{equation}
For the function $\phi(x) = f(Px)$ we have that $AP\dot{x}_0 = b$. Hence, the BFGS KKT matrix for $\phi$ is
\begin{equation}
\begin{bmatrix} \dot{B}_k & P^\top A^\top\\ AP & 0 \end{bmatrix} \begin{bmatrix} \dot{d}_k\\ \dot{w}_k \end{bmatrix} = - \begin{bmatrix} \nabla{\phi(\dot{x}_k)}\\ 0 
\end{bmatrix},
\end{equation}

\begin{equation}
\begin{bmatrix} P^\top B_k P & P^\top A^\top\\ AP & 0 \end{bmatrix} \begin{bmatrix} \dot{d}_k\\ \dot{w}_k \end{bmatrix} = - \begin{bmatrix} P^\top \nabla{f(P\dot{x}_k)}\\ 0 
\end{bmatrix},
\end{equation}

\begin{equation}
\begin{bmatrix} P^\top & 0 \\ 0 & I \end{bmatrix}
\begin{bmatrix} B_k & A^\top\\ A & 0 \end{bmatrix}
\begin{bmatrix} P & 0 \\ 0 & I \end{bmatrix}
\begin{bmatrix} \dot{d}_k\\ \dot{w}_k \end{bmatrix} 
= - \begin{bmatrix} P^\top & 0 \\ 0 & I \end{bmatrix}
\begin{bmatrix} \nabla{f(x_k)}\\ 0 
\end{bmatrix},
\end{equation}

\begin{equation}
\begin{bmatrix} B_k & A^\top\\ A & 0 \end{bmatrix}
\begin{bmatrix} P & 0 \\ 0 & I \end{bmatrix}
\begin{bmatrix} \dot{d}_k\\ \dot{w}_k \end{bmatrix} 
= - \begin{bmatrix} \nabla{f(x_k)}\\ 0 
\end{bmatrix},
\end{equation}
Therefore, we have that
\begin{equation}
\begin{bmatrix} P & 0 \\ 0 & I \end{bmatrix}
\begin{bmatrix} \dot{d}_k\\ \dot{w}_k \end{bmatrix} 
= \begin{bmatrix} d_k\\ w_k \end{bmatrix} 
\end{equation}

\begin{equation}
    d_k = P\dot{d}_k
\end{equation}
Hence, we obtain that
\begin{equation*}
    x_{k + 1} = x_k - \eta_k d_k = P\dot{x}_k - \eta_k P \dot{d}_k = P(\dot{x}_k - \eta_k \dot{d}_k ) = P \dot{x}_{k + 1}.
\end{equation*}
Suppose that $\dot{s}_k = \dot{x}_{k + 1} - \dot{x}_k$ and $\dot{y}_k = \nabla{\phi(\dot{x}_{k + 1})} - \nabla{\phi(\dot{x}_k)}$, we have that $s_k = x_{k + 1} - x_k = P\dot{s}_k$ and $y_k = \nabla{f(x_{k + 1})} - \nabla{f(x_k)} = \nabla{f(P\dot{x}_{k + 1})} - \nabla{f(P\dot{x}_k)} = (P^\top)^{-1}(\nabla{\phi(\dot{x}_{k + 1})} - \nabla{\phi(\dot{x}_k)}) = (P^\top)^{-1}\dot{y}_k$. Hence, we have that
\begin{equation}
    \begin{split}
        B_{k + 1} & = B_k - \frac{B_k s_k s_k^\top B_k}{s_k^\top B_k s_k} + \frac{y_k y_k^\top}{s_k^\top y_k} \\
        & = (P^{-1})^\top \dot{B}_k P^{-1} - \frac{(P^{-1})^\top \dot{B}_k P^{-1} P \dot{s}_k \dot{s}_k^\top P^\top (P^{-1})^\top \dot{B}_k P^{-1}}{\dot{s}_k P^\top (PP^{-1})^\top \dot{B}_k P^{-1} P \dot{s}_k} + \frac{(P^\top)^{-1}\dot{y}_k \dot{y}_k^\top P^{-1}}{\dot{s}_k P^\top (P^\top)^{-1}\dot{y}_k} \\
        & = (P^{-1})^\top \left(\dot{B}_k - \frac{\dot{B}_k \dot{s}_k \dot{s}_k^\top \dot{B}_k}{\dot{s}_k^\top \dot{B}_k \dot{s}_k} + \frac{\dot{y}_k \dot{y}_k^\top}{\dot{s}_k^\top \dot{y}_k}\right)P^{-1} \\
        & = (P^{-1})^\top \dot{B}_{k + 1} P^{-1}.
    \end{split}
\end{equation}
Hence, we prove that $x_{k + 1} = P\dot{x}_{k + 1}$ and $B_{k + 1} = (P^{-1})^\top \dot{B}_{k + 1} P^{-1}$. Therefore, we prove that $\dot{x}_t = P^{-1}x_t$ and $\dot{B}_t = P^\top B_t P$ for any $t \geq 0$ using induction and the BFGS LECO method is affine invariant.
    
\subsection{Proof of Lemma~\ref{lemma:concordance}}\label{sec:proof_concordance}

For any $x, y, z, w \in \mathbb{R}^{d - p}$, notice that $\tilde{f}(x) = f(Fx + \tilde{x})$ where $A\tilde{x} = b$. We have that $\nabla^2{\tilde{f}(x)} = F^\top \nabla^2{f(Fx + \tilde{x})} F$. Hence, we obtain that
\begin{equation}
    \begin{split}
        & \nabla^2{\tilde{f}(x)} - \nabla^2{\tilde{f}(y)} \\
        = & F^\top (\nabla^2{f(Fx + \tilde{x})} - \nabla^2{f(Fy + \tilde{x})}) F \\
        \leq & M\sqrt{(Fx - Fy)^\top \nabla^2{f(Fz + \tilde{x})} (Fx - Fy) }F^\top \nabla^2{f(Fw + \tilde{x})} F \\
        = & M\sqrt{(x - y)^\top F^\top \nabla^2{f(Fz + \tilde{x})} F(x - y) }F^\top \nabla^2{f(Fw + \tilde{x})} F \\
        = & M\sqrt{(x - y)^\top \nabla^2{\tilde{f}(z)} (x - y) } \nabla^2{\tilde{f}(w)} \\
    \end{split}
\end{equation}
Where the inequality is due to that $f$ satisfies Assumption~\ref{ass_self_concodant} with parameter $M$. Hence, using definition of Assumption~\ref{ass_self_concodant}, we prove the Lemma~\ref{lemma:concordance}.

\subsection{Proof of Theorem~\ref{thm:concordance}}\label{sec:proof_thm_3}

We define the universal constants $\{\varsigma\}_{i = 1}^{8}$ as
\begin{equation*}
    \varsigma_1 := \min \bigg\{\frac{1}{16},  \frac{4}{M^2}\omega\left(\frac{1}{32}\right),  \frac{4}{M^2}\omega\left(\frac{\sqrt{2(1 - \alpha)} - 1}{2}\right)\!,  \frac{4}{M^2}\omega\left(\frac{1}{2}\left(\frac{1}{\sqrt{1 - \beta}} -\! 1\right)\right) \bigg\}, \\
\end{equation*}
\begin{equation*}
    \varsigma_2 := \max\left\{\frac{15}{16}, \ \frac{1}{\sqrt{2(1 - \alpha)}}\right\},
\end{equation*}
\begin{equation*}
    \varsigma_{3} := \frac{1}{\sqrt{1 - \beta}} \qquad \varsigma_{4} := \frac{1}{\min\{\omega(\varsigma_2 - 1), \omega(\varsigma_3 - 1)\}},
\end{equation*}
\begin{equation*}
    \varsigma_5 := \max\left\{\frac{2 + ({2}/{\varsigma_2})}{2\varsigma_2 - 17/16}, \ \frac{4\varsigma_3}{2\varsigma_2 - 17/16}\right\}, \qquad \varsigma_6 := \log{\frac{1}{2\alpha(1 - \beta)}},\\
\end{equation*}
\begin{equation*}
    \varsigma_7 := 1 + \varsigma_4\varsigma_6 + \varsigma_5, \qquad \varsigma_8 := 2 + 2\varsigma_4\varsigma_6 + 2\varsigma_5 + \frac{2\varsigma_2 - 1/16 - \log{\varsigma_2}}{2\varsigma_2 - 17/16}.
\end{equation*}
From Theorem~\ref{thm:equivalence} we know that solving linear equality constrained Problem~\eqref{eq:problem} by BFGS method in Algorithm~\ref{alg:2} is equivalent to solving unconstrained Problem~\eqref{eq:reduced} by classical BFGS method. From Lemma~\ref{lemma:concordance} we know that Problem~\eqref{eq:reduced} satisfied Assumptions~\ref{ass_self_concodant} with parameter $M$. Therefore, Theorem~\ref{thm:concordance} hold by directly applying Theorem 4.3 from \cite{qiujiang2025quasinewton}.

\end{document}